\documentclass[11pt,a4paper,reqno]{amsart}

\usepackage[T1]{fontenc}
\usepackage[utf8]{inputenc}
\usepackage{lmodern}
\usepackage{amsmath,amssymb,mathtools}
\usepackage[expansion=false]{microtype}
\usepackage[margin=29mm]{geometry}
\usepackage{booktabs,array,enumitem,needspace}
\usepackage{xcolor,tikz}

\usepackage{placeins}
\usetikzlibrary{calc,decorations.pathreplacing}

\tikzset{
	obs/base/.style={font=\small,text=black,line cap=round,line join=round},
	obs/vertex/.style={circle,fill=black,draw=black,line width=.65pt,
		inner sep=0pt,minimum size=4.8pt},
	obs/edge/.style={draw=black,line width=.95pt},
	obs/title/.style={font=\small,align=center},
	obs/note/.style={font=\footnotesize,align=center},
	obs/label/.style={font=\footnotesize,inner sep=2pt}
}

\tikzset{
	obs/oval/.style={draw=black,line width=.8pt},
	obs/brace/.style={draw=black,line width=.65pt,decorate,
		decoration={brace,mirror,amplitude=3.5pt}},
	obs/dots/.style={font=\small,inner sep=0pt}
}

\makeatletter
\renewcommand{\section}{\@startsection{section}{1}%
	{\z@}{.7\linespacing\@plus\linespacing}{.5\linespacing}%
{\normalfont\bfseries\centering\let\@secnumfont\bfseries}}
\makeatother

\makeatletter
\renewcommand{\subsection}{\@startsection{subsection}{2}%
	{\z@}{.5\linespacing\@plus.7\linespacing}{.3\baselineskip}%
	{\normalfont\bfseries\let\@secnumfont\bfseries}}
\makeatother

\usepackage[hidelinks,pdfencoding=auto,psdextra]{hyperref}
\usepackage[nameinlink,noabbrev]{cleveref}

\newtheorem{theorem}{Theorem}[section]
\newtheorem{conjecture}[theorem]{Conjecture}
\newtheorem{lemma}[theorem]{Lemma}

\newtheorem{corollary}[theorem]{Corollary}
\theoremstyle{definition}

\crefname{theorem}{theorem}{theorems}
\Crefname{theorem}{Theorem}{Theorems}
\crefname{lemma}{lemma}{lemmas}
\Crefname{lemma}{Lemma}{Lemmas}
\Crefname{conjecture}{Conjecture}{Conjectures}
\crefname{proposition}{proposition}{propositions}
\Crefname{proposition}{Proposition}{Propositions}
\crefname{corollary}{corollary}{corollaries}
\Crefname{corollary}{Corollary}{Corollaries}
\crefname{definition}{definition}{definitions}
\Crefname{definition}{Definition}{Definitions}

\newcommand{\F}{\mathbb Z_3}
\newcommand{\Z}{\mathbb Z_3}
\newcommand{\claw}{K_{1,3}}
\newcommand{\fork}{S_{1,1,3}}

\setlist{itemsep=3pt,topsep=5pt}
\tikzset{pattern graph/.style={obs/base,line width=1pt}}
\title{Forbidden pairs for nowhere-zero $3$-flows in $3$-edge-connected graphs}

\author{Hongli Liao}
\thanks{School of Mathematical Sciences and LPMC,
	Nankai University, Tianjin 300071, China. 
Email: \texttt{hongli.liao@mail.nankai.edu.cn}.}
\date{}
\hypersetup{pdftitle={Forbidden pairs for nowhere-zero 3-flows in 3-edge-connected graphs}}
\date{}
\begin{document}
	
	\begin{abstract}
		Tutte conjectured that every $4$-edge-connected graph admits a nowhere-zero $3$-flow. At edge-connectivity three, odd wheels are planar graphs without a nowhere-zero $3$-flow.     
		We investigate forbidden induced subgraph conditions for the existence of nowhere-zero $3$-flows in $3$-edge-connected graphs. A graph is $\{S,T\}$-free if it contains neither $S$ nor $T$ as an induced subgraph.
		We characterize all pairs $\{S,T\}$ for which every $3$-edge-connected $\{S,T\}$-free graph of sufficiently large order admits a nowhere-zero $3$-flow, without assuming that $S$ or $T$ is connected.
		The same characterization holds for connected graphs of minimum degree at least three.
	\end{abstract}
	\maketitle
	\section{Introduction}
	
	Our forbidden subgraph results concern finite simple graphs. In flow arguments we also allow loopless multigraphs and count parallel edges with multiplicity when taking degrees.
	For notation and terminology  not defined here, we refer to Bondy and Murty \cite{Bondy2008}.
	
	Let $G$ be a graph and $D$ an orientation of $G$.
	For a vertex $v\in V(G)$,
	let $E^{+}(v)$ denote the set of edges directed away from  $v$ and $E^{-}(v)$
	the set of edges directed towards  $v$. Let $A$ denote an (additive) abelian
	group with identity $0$ and $A^{*}=A-\{0\}$. We define
	$F(G,A)=\{f:E(G)\to A\}$ and $F^{*}(G,A)=\{f:E(G)\to A^{*}\}$.
	For a given function $f\in F(G,A)$, define $\partial f:V(G)\to A$
	by 
	\[
	\partial f(v)
	= \sum_{e\in E^{+}(v)} f(e)
	- \sum_{e\in E^{-}(v)} f(e),
	\]
	for each vertex $v\in V(G)$, where ``$\sum$'' refers to the addition in $A$. For a graph $G$,
	a function $b:V(G)\to A$ is an \emph{$A$-valued zero-sum function}
	on $G$ if $\sum_{v\in V(G)} b(v)=0$. A graph $G$ is
	\emph{$A$-connected} if $G$ has an orientation $D$ such that for
	every $A$-valued zero-sum function $b$ on $G$, there exists a
	function $f\in F^{*}(G,A)$ such that $\partial(f)=b$. If $b=0$,
	then $f$ is called a \emph{nowhere-zero $A$-flow}.
	\emph{A nowhere-zero \(k\)-flow} ($k$-NZF) of \(G\) is an integer-valued function \(f\) on \(E(G)\) such that \(0 < |f(e)| < k\) for each \(e \in E(G)\), and for each vertex \(v \in V(G)\), \(\partial f(v) = 0\).
	The \emph{flow number} $F(G)$ of a bridgeless graph $G$ is the least
	integer $k\ge 2$ for which $G$ admits a nowhere-zero $k$-flow. 
	Thus $G$ admits a nowhere-zero $3$-flow if and only if $F(G)\le 3$.

	%The study of nowhere-zero flows originated with Tutte~\cite{Tutte1954} as a generalization of vertex-coloring in planar graph. For the famous $4$-coloring theorem in planar graph, Tutte in \cite{Tutte1954} proposed the $5$-flow conjecture. Gr\"otzsch's theorem \cite{} asserts that every planar graph with girth at least $4$ is $3$-colorable, and Tutte CITE1976 proposed the following $3$-flow conjecture.
	
	The study of nowhere-zero flows was initiated by
	Tutte~\cite{Tutte1949,Tutte1954} as a generalization of the
	dual formulation of vertex coloring of planar graphs.
	Motivated by the Four Color Conjecture, Tutte~\cite{Tutte1954}
	proposed the $5$-flow conjecture.
	Gr\"otzsch's theorem~\cite{Grotzsch} asserts that every planar
	graph of girth at least four is $3$-colorable.
	In 1972, Tutte proposed the following $3$-flow conjecture
	(see \cite[Unsolved Problem~48]{BondyMurty1976} and
	\cite{Torus}).

	%Two classical conjectures in this area are stated as follows.
	
	\begin{conjecture}[Tutte]\label{conj:tutte}
		Every $4$-edge-connected graph admits a
		nowhere-zero $3$-flow.
	\end{conjecture}

	%At edge-connectivity six, one can prescribe any $\mathbb Z_3$-valued zero-sum boundary at the vertices.
	
	%\begin{theorem}[Lov\'asz, Thomassen, Wu, and Zhang,~\cite{LTWZ}]\label{thm:six-edge}
	%Every $6$-edge-connected graph is $\mathbb{Z}_3$-connected and hence admits a nowhere-zero $3$-flow.
	%\end{theorem}
	
	%\XY{(write simply)(See CITE for partial progressions of $3$-flow conjecture.)
		
		Several sufficient conditions for the existence of a nowhere-zero
		$3$-flow have been obtained in terms of small odd edge cuts
		\cite{LTWZ,ChenNing}. Kochol~\cite{Kochol} also gave an equivalent
		formulation of \Cref{conj:tutte} in terms of $3$-edge-cuts.
		A minor is obtained by deleting vertices or edges and contracting edges.
		By a theorem of Robertson and Seymour~\cite{RS1990}, for each closed
		surface $\Sigma$, there exists a finite family $\mathcal{F}$ of graphs
		such that a graph can be embedded in $\Sigma$ if and only if it has
		no member of $\mathcal{F}$ as a minor.
		Thus, requiring a graph to be embeddable in a fixed surface is
		equivalent to forbidding a finite family of graphs as minors.
		In particular, by Wagner's theorem~\cite{Wagner1937}, a graph is
		planar if and only if it is both $K_5$-minor-free and
		$K_{3,3}$-minor-free.
		In its dual form, the Gr\"unbaum--Aksionov extension of
		Gr\"otzsch's theorem~\cite{Grunbaum1963,Aksenov1974} states that
		every bridgeless planar graph with at most three cuts of size three
		admits a nowhere-zero $3$-flow.
		Steinberg and Younger~\cite{SY} gave a flow proof of this result and
		proved that one such cut is allowed for a bridgeless graph embedded
		in the projective plane. Li, Ma, Miao, Shi, Wang, and Zhang proved
		\Cref{conj:tutte} for graphs that become planar on deletion of one edge
		and for graphs embeddable in the torus~\cite{Torus}.
		For the torus, their stronger result requires only that every odd edge
		cut have size at least five.
		Hertrich, Schr\"oder, and Steiner~\cite{HSS} showed that every
		$4$-edge-connected $K_{3,3}$-minor-free graph admits a nowhere-zero
		$3$-flow, which strengthens the dual form of Gr\"otzsch's theorem.
	However, at edge-connectivity three,  odd wheels already provide planar counterexamples
	of arbitrarily large order. An odd wheel is obtained from an odd
	cycle by adding a vertex adjacent to every vertex of the cycle.
	%	XY{To see this, use the modulo $3$-orientation
		%		in \Cref{fnd:lift-integer}. Summing the vertex equations on one side of
		%		a cut shows that the number of edges directed out of that side minus
		%		the number directed into it is divisible by three. On a cut of size
		%		three, all edges must therefore point the same way. In a wheel with an
		%		odd rim, each rim vertex has degree three, so sources and sinks would
		%		have to alternate around an odd cycle.}\XY{
		By \Cref{fnd:lift-integer}, a nowhere-zero $3$-flow would force sources and sinks to alternate around the odd rim. Hence odd wheels admit no nowhere-zero 3-flow. 
		 Thus, even forbidding $K_{3,3}$ minor and $K_5$ minor leaves infinitely many counterexamples among $3$-edge-connected graphs. 
         %This shows that $3$-edge-connectivity and the exclusion of  $K_{3,3}$ minor and $K_5$ minor  are not sufficient to guarantee the existence of a nowhere-zero $3$-flow.%, which motivates us to consider forbidding induced subgraphs in $3$-edge-connected graphs. %\XY{how to zhuanzhe dao yanjiu 3-egde-conn and induced-free subgraph} 

		In this paper, we mainly focus on the exclusions that prescribe both the edges and the nonedges among the chosen vertices. 
		Let $H$ be a given graph. A graph $G$ is \emph{$H$-free} if $G$ contains no induced subgraph isomorphic to $H$.
		Note that if $H_1$ is an induced subgraph of $H_2$,
		then an \emph{$H_1$-free} graph is also \emph{$H_2$-free}. 
		For a family $\mathcal{H}$ of graphs, $G$ is \emph{$\mathcal{H}$-free} if $G$ is \emph{$H$-free} for every $H \in \mathcal{H}$.
		In this context, it is common to call such a graph \( H \) (or a member of a class \( \mathcal{H} \)) a \emph{forbidden subgraph}.
		We call \( \mathcal{H} \) a \emph{forbidden pair} if \( |\mathcal{H}| = 2 \). For two sets \( \mathcal{H}_1 \) and \( \mathcal{H}_2 \), we write \( \mathcal{H}_1 \preceq \mathcal{H}_2 \) to denote that every graph in $\mathcal{H}_2$ contains some graph in $\mathcal{H}_1$ as an induced subgraph.
		Thus, if \( \mathcal{H}_1 \preceq \mathcal{H}_2 \), then every \( \mathcal{H}_1 \)-free graph is \( \mathcal{H}_2 \)-free.

		%The images of different components of an induced subgraph have no edges between them. A graph on at least two vertices is \emph{$3$-edge-connected} if deleting any set of at most two edges leaves it connected. Equivalently, every nonempty proper subset of its vertices sends at least three edges to its complement. Indeed, any set of edges whose deletion disconnects a graph contains the cut of a remaining component. In particular, a $3$-edge-connected graph has minimum degree at least three.

		Forbidden induced subgraphs give further results at edge-connectivity
		four. Lai~\cite{Lai2000} proved that every
		$4$-edge-connected chordal graph is $A$-connected for every abelian
		group $A$ of order at least three. A graph is chordal if it has no induced cycle of length at least four.  
		For $A=\mathbb Z_3$,
		Fukunaga~\cite{Fukunaga} extended this result to graphs with no induced
		house, domino, or cycle of length at least five. Here a house consists
		of a $4$-cycle and a vertex adjacent to precisely the two ends of one
		of its edges. A domino consists of two $4$-cycles sharing one edge,
		with no further edges. Taking the zero boundary gives a nowhere-zero
		$3$-flow in each of these graph classes. 
		%Forbidding an independent set gives another example.  
		%Forbidding an independent set gives another example. A graph is $nK_1$-free if and only if it contains no independent set of size $n$. 
		Another example arises from forbidding an independent set of size $n$, that is, from considering $nK_1$-free graphs. 
		%\XY{add fobid independent set ie $nK_1$-free.}
		Li, Luo, and
		Wang~\cite{LiLuoWang2018} proved that every
		$4$-edge-connected graph with $\alpha(G)\le3$ admits a nowhere-zero
		$3$-flow. They obtained the same conclusion for $\alpha(G)\le4$ when
		$|V(G)|\ge21$. %At edge-connectivity three, identify a vertex of $K_4$ with a vertex of $K_n$ $(n\ge4)$ to obtain $G_7$ of \Cref{sec:counterexamples}. Both cliques remain connected after two edge deletions and share a vertex. The graph is chordal with independence number two, yet its three vertices outside $K_n$ form a triangle of degree-three vertices, precluding a nowhere-zero $3$-flow. For $n\ge5$ it has exactly four cuts of size three. A cut splitting $K_n$ has size at least $n-1$, and a set of $j$ vertices outside $K_n$ sends $j(4-j)$ edges across. The four cuts separate a single such vertex or all three from $K_n$. 
		%\XY{??Thus even among chordal graphs one can forbid $3K_1$ and still have arbitrarily large counterexamples.} 

		%Which second forbidden graph suffices in this case, and which pairs suffice in general? 
		%In 2016, Li and Liu~\cite{LiLiu} characterized $\mathbb{Z}_3$-connectivity in $2$-connected simple graphs for the forbidden pairs $\{K_{1,3},Z_1\}$ and $\{K_{1,3},Z_2\}$. For the latter pair, they proved the following result.
		
		%\begin{theorem}[Li and Liu, \cite{LiLiu}]\label{thm:li-liu}
		%Let $G$ be a $2$-connected simple $\{K_{1,3},Z_2\}$-free graph. Then $G$ is not $\mathbb{Z}_3$-connected if and only if $G$ is isomorphic to one of the twenty exceptional graphs specified in \cite{LiLiu} or to a cycle $C_n$ for some $n\geq3$.
		%\end{theorem}

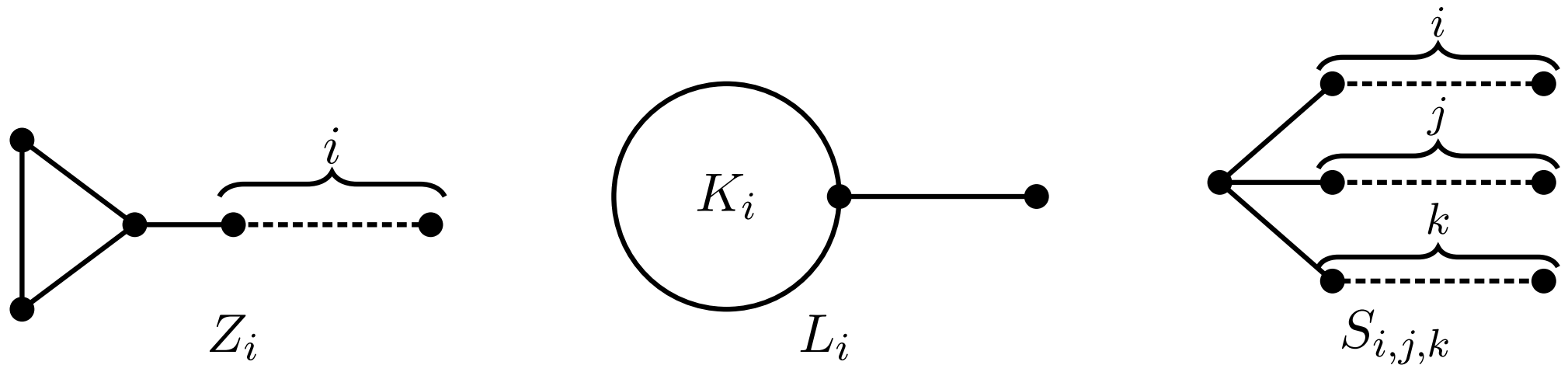
\begin{figure}[h]
			\centering
			\scalebox{1.2}{ 
				\begin{tikzpicture}[scale=1.0]
					\begin{scope} 
						\fill (-0.5,1.2) circle (2.5pt);
						\fill (-0.5,0) circle (2.5pt);
						\fill (0.3,0.6) circle (2.5pt);
						\fill (1.0,0.6) circle (2.5pt);
						\fill (2.4,0.6) circle (2.5pt);
						\draw[line width=1pt,dashed, dash pattern=on 2pt off 1pt] (1.0,0.6) -- (2.4,0.6);
						\draw [line width=1pt](-0.5,0) -- (-0.5,1.2);
						\draw [line width=1pt](0.3,0.6) -- (-0.5,1.2);
						\draw [line width=1pt](-0.5,0) -- (0.3,0.6);
						\draw [line width=1pt](0.3,0.6) -- (1.0,0.6);
						\draw[line width=1pt,decorate,decoration={brace,amplitude=5pt}] (0.9,0.8) -- (2.5,0.8);
						\node[above] at (1.7,0.9) {$i$};
						\node at (1,-0.2) {$Z_i$};
						
						\begin{scope}[shift={(5cm,0.3cm)}]
							\draw[line width=1pt] (-0.5,0.5) circle (0.8cm); 
							\fill (0.3,0.5) circle (2.5pt);
							\fill (1.7,0.5) circle (2.5pt);
							\draw [line width=1pt](0.3,0.5) -- (1.7,0.5);
							\node at (-0.5,0.5) {$K_i$};
							
							\node at (0.2,-0.5) {$L_i$};
						\end{scope} 
						
						\begin{scope}[shift={(8.5cm,0.3cm)}]
							% \fill (-0.5,1.2) circle (2.5pt);
							\fill (-0.5,0.6) circle (2.5pt);
							\fill (0.3,0.6) circle (2.5pt);
							\fill (1.8,0.6) circle (2.5pt);
							%\fill (2.4,0.6) circle (2.5pt);
							\fill (1.8,-0.1) circle (2.5pt);
							\fill (0.3,-0.1) circle (2.5pt);
							\fill (1.8,1.3) circle (2.5pt);
							\fill (0.3,1.3) circle (2.5pt);
							\draw[line width=1pt,dashed, dash pattern=on 2pt off 1pt] (0.3,0.6) -- (1.8,0.6);
							% \draw [line width=1pt](-0.5,0.6) -- (-0.5,1.2);
							%  \draw [line width=1pt](0.3,0.6) -- (-0.5,1.2);
							\draw [line width=1pt](-0.5,0.6) -- (0.3,0.6);
							% \draw [line width=1pt](0.3,0.6) -- (1.0,0.6);
							\draw[line width=1pt,decorate,decoration={brace,amplitude=5pt}] (0.2,0.7) -- (1.9,0.7);
							\node[above,font=\footnotesize] at (1.05,0.8) {$j$};
							\draw [line width=1pt](-0.5,0.6) -- (0.3,1.3);
							\draw[line width=1pt,dashed, dash pattern=on 2pt off 1pt] (1.8,-0.1) -- (0.3,-0.1);
							\draw[line width=1pt,decorate,decoration={brace,amplitude=4pt}] (0.2,0.) -- (1.9,0.);
							\node[above,font=\footnotesize] at (1.05,0.1) {$k$};
							\draw [line width=1pt](-0.5,0.6) -- (0.3,-0.1);
							\draw[line width=1pt,dashed, dash pattern=on 2pt off 1pt] (0.3,1.3) -- (1.8,1.3);
							\draw[line width=1pt,decorate,decoration={brace,amplitude=5pt}] (0.2,1.4) -- (1.9,1.4);
							\node[above,font=\footnotesize] at (1.05,1.5) {$i$};
							\node at (0.75,-0.5) {$S_{i,j,k}$};
						\end{scope} 
						
					\end{scope}                
				\end{tikzpicture}
			}
			\vspace{-3.9 pt}
			\caption{Some special graphs which are needed}\label{fig:regular}  
		\end{figure}

		In this paper, we characterize all pairs $\{S,T\}$ for which every sufficiently large $3$-edge-connected $\{S,T\}$-free graph has a nowhere-zero $3$-flow. Either or both of $S,T$ may be disconnected. 
        %The order threshold may depend on $S$ and $T$. Since there are only finitely many simple graphs of bounded order up to isomorphism, this is equivalent to allowing finitely many exceptions. 
        We first introduce the following notation. Let $K_n$, $K_{i,j}$, and $P_n$ denote the complete graph on $n$ vertices, the complete bipartite graph with partite sets of sizes $i$ and $j$, and the path on $n$ vertices, respectively. We write $K_n^-=K_n-e$ for the graph obtained from $K_n$ by deleting an edge $e$. For $r\geq 2$, the graph $K_{1,r}$ is called a \emph{star}, and $K_{1,3}$ is called a \emph{claw}. The graphs $Z_i$, $L_i$, and $S_{i,j,k}$ are illustrated in \Cref{fig:regular}. For two vertex-disjoint graphs $H_1$ and $H_2$, we denote their disjoint union by $H_1\cup H_2$. For a positive integer $r$, we write $rH$ for the disjoint union of $r$ graphs isomorphic to $H$. The following graphs play an important role as well.
		
		$\bullet$  $Z_i \ (i \geq 1)$ is the graph obtained by identifying a vertex of a $K_3$ with an end-vertex of a $P_{i+1}$.
		
		$\bullet$ $L_i$ $(i\ge1)$ is the graph obtained from a complete graph
		$K_i$ by adding a new vertex adjacent to exactly one vertex of $K_i$.
		
		%Thus $L_3=Z_1$, also called the \emph{$Z_1$}. 
		
		$\bullet$ $S_{i,j,k}$ $(i,j,k\ge1)$ is the tree obtained by identifying one endvertex of each of three disjoint paths of lengths $i,j,k$, respectively. %Lengths are measured in edges.

		In \Cref{fig:regular}, the brace on each path counts its vertices other
		than the vertex at which it is attached.
		
		If the graph $S$ of order zero is allowed as a forbidden graph, then no graph is $\{S,T\}$-free for any graph $T$, since every graph contains $S$ as an induced subgraph. A $K_1$-free graph has no vertices, and a $K_2$-free graph has no edges. It follows that neither class contains a $3$-edge-connected graph. Moreover, every $2K_1$-free graph is complete, and $K_n$ admits a nowhere-zero $3$-flow for $n\geq 5$ by \Cref{fnd:special graphs}. This settles the case of forbidden graphs of order at most two. We now determine which graphs of order at least three suffice as single forbidden graphs.
		
		\begin{theorem}\label{thm:single}
			Let $H$ be a graph of order at least three.
			There exists an integer $n_0$ such that every
			$3$-edge-connected $H$-free graph of order at least $n_0$ has a nowhere-zero $3$-flow if
			and only if $H$ is an induced subgraph of $P_3$ or $K_1\cup K_2$.
		\end{theorem}
		
		%If one member is induced in $P_3$ or $K_1\cup K_2$, then the pair has the required property regardless of the other member, by the cases of order at most two and \Cref{thm:single}. 
		If either $S$ or $T$ is an induced subgraph of $P_3$ or $K_1\cup K_2$,
		then every $3$-edge-connected $\{S,T\}$-free graph of order at least
		five admits a nowhere-zero $3$-flow, by the cases of order at most two
		and the proof of \Cref{thm:single}. 
		If $S$ and $T$ are isomorphic,
		forbidding the pair is the same as forbidding a single graph.
		The following theorem treats the remaining pairs.

		\begin{theorem}\label{thm:main}
			Let $S,\ T$ be a pair of graphs such that neither \( S \) nor \( T \)  is an induced subgraph of \( P_3 \) or  $K_1\cup K_2$. 
			Then there exists an integer $n_0$ such that every
			$3$-edge-connected $\{S,T\}$-free graph of order at least $n_0$ admits a
			nowhere-zero $3$-flow if and only if one of the following holds (up to symmetry): 
			\begin{enumerate}[label=\textup{(\arabic*)},ref=\thetheorem\textup{(\arabic*)}]
				\item\label[theorem]{case:claw} $\{S,T\}\preceq\{K_{1,3},2K_3\}$; 
				\item\label[theorem]{case:$Z_1$} $\{S,T\}\preceq\{Z_1,S_{1,1,3}\}$, $\{Z_1,K_{1,3}\cup 2K_1\}$, or $\{Z_1,P_3\cup sK_1\}$ for some integer $s\ge1$;   
				\item\label[theorem]{case:twok} $\{S,T\}\preceq\{K_{2,t},2K_2\}$ for some integer $t\ge2$;
				\item\label[theorem]{thm:case4} $\{S,T\}\preceq\{3K_1,K_3\cup K_a\}$ for some integer $a\ge3$;
				\item\label[theorem]{thm:case5} $\{S,T\}\preceq\{rK_1,K_2\cup K_a\}$ for some integers $r\ge4$ and $a\ge2$;
				\item\label[theorem]{thm:case6} $\{S,T\}\preceq\{rK_1,L_b\}$ for some integers $r\ge3$ and $b\ge3$.
			\end{enumerate}
		\end{theorem}

		%To prove sufficiency, we use group connectivity, introduced by Jaeger, Linial, Payan, and Tarsi~\cite{JLPT1992}, to construct nowhere-zero $3$-flows. Conversely,  we use the families of $3$-edge-connected graphs with no nowhere-zero $3$-flow to prove necessity in the next section of this paper.
		
		%We collect the flow lemmas in \Cref{sec:fnd} and prove sufficiency in \Cref{sec:sufficient}. In \Cref{sec:obstructions}, we construct families of counterexamples to establish necessity, completing the proofs of the main results.

%		We shall use the following additional notation throughout the paper. For a simple graph $G$ and a vertex $v\in V(G)$, let $V(G)$, $E(G)$, $\Delta(G)$, $\delta(G)$, $\alpha(G)$, $\omega(G)$, $\chi(G)$, $N_G(v)$, and $d_G(v)$ denote, respectively, the vertex set, edge set, maximum degree, minimum degree, independence number, number of connected components, chromatic number, neighborhood of $v$, and degree of $v$. For two vertex-disjoint graphs $H_1$ and $H_2$, their \emph{join} $H_1\vee H_2$ is obtained from $H_1\cup H_2$ by adding all possible edges between $V(H_1)$ and $V(H_2)$.

We shall use the following additional notation throughout the paper. 
        For a simple graph $G$, let $V(G)$, $E(G)$, $\Delta(G)$,
$\delta(G)$, $\alpha(G)$, $\omega(G)$, $\chi(G)$, and
$\overline{G}$ denote the vertex set, edge set, maximum degree,
minimum degree, independence number, number of connected
components, chromatic number, and complement of $G$, respectively.
For $S\subseteq V(G)$, let $G[S]$ denote the subgraph induced by $S$.
For two vertex-disjoint graphs $H_1$ and $H_2$, their \emph{join}
$H_1\vee H_2$ is obtained from $H_1\cup H_2$ by adding all
possible edges between $V(H_1)$ and $V(H_2)$.

For $v\in V(G)$, let $N_G(v)$ and $d_G(v)$ denote the
neighborhood and degree of $v$, respectively, when the graph is clear from the context, we simply write
$N(v)$ and $d(v)$. 
Let $N[v]=N(v)\cup\{v\}$, and for $X\subseteq V(G)$,
let $N_X(v)=N(v)\cap X$ and $d_X(v)=|N_X(v)|$.
For disjoint subsets $X,Y\subseteq V(G)$, let $E(X,Y)$
denote the set of edges between $X$ and $Y$, and let
$e(X,Y)=|E(X,Y)|$.
For $v\notin Y$, write $E(v,Y)=E(\{v\},Y)$ and
$e(v,Y)=|E(v,Y)|$.
		
	%	\XY{(Apply AI to obtain a better organization like that in 2-edge-connected) 
			The remainder of this paper is organized as follows. In \Cref{sec:obstructions}, we establish necessity by constructing families of $3$-edge-connected graphs that do not admit a nowhere-zero $3$-flow. In \Cref{sec:fnd}, we collect some preliminary results on flows and group connectivity. In \Cref{sec:sufficient}, we prove a series of theorems that together establish sufficiency. Our main tool for constructing nowhere-zero $3$-flows is group connectivity, a notion introduced by Jaeger, Linial, Payan, and Tarsi~\cite{JLPT1992}.
			%}

		%we give the following notation which used in this paper. For a simple graph $G=(V(G),E(G))$, we denote by $V(G)$, $E(G)$,  $\Delta(G)$, $\delta(G)$, $N_G(v)$, $d_G(v)$ the vertex set, edge set, maximum degree, minimum degree, set of neighbors of a vertex $v$, number of edges  that are incident with \(v\)  of $G$, respectively. Besides, we use $\alpha(G)$ and $\omega (G)$ to denote the \emph{independence number} and  \emph{component number} of $G$, respectively.  For two vertex-disjoint graphs $H_1$ and $H_2$,  the join $H_1 \vee H_2$ is obtained from $H_1 \cup H_2$ by adding all possible edges between $V(H_1)$ and $V(H_2)$. 

		\section{3-edge-connected graphs without 3-NZF and the necessity}
		\label{sec:obstructions}
		
		In this section, we prove the necessity parts of
		\Cref{thm:single,thm:main}. We first recall the relation between
		modulo $3$-orientations and nowhere-zero $3$-flows. We then
		construct families of $3$-edge-connected graphs of arbitrarily
		large order admitting no nowhere-zero $3$-flow. By considering
		the induced subgraphs of these graphs, we determine the possible
		forbidden subgraphs and forbidden pairs.
		
		\subsection{Modulo \texorpdfstring{$3$}{3} orientations and integer flows}
		
		%We use Tutte's equivalence between integer flows and group flows (Equivalence of (i) and (ii), see \cite{Tutte1949}), and equivalence between flow and modulo orientation (Equivalence of (i)(ii) and (iii), see \cite{Jaeger1988}).
		
		We recall two equivalent formulations of nowhere-zero $3$-flows.
		In \Cref{fnd:lift-integer}, the equivalence of \textup{(i)} and
		\textup{(ii)} follows from a result of Tutte~\cite{Tutte1949}. For the equivalence of
		\textup{(i)} and \textup{(iii)}, see \cite{Jaeger1988}.
		
		\begin{lemma}\label{fnd:lift-integer}
			For a graph $G$, the following conditions are equivalent:
			\begin{enumerate}[label=\textup{(\roman*)}]
				\item $G$ has a nowhere-zero integer $3$-flow;
				\item $G$ has a nowhere-zero $\F$-flow;
				\item $G$ has an orientation such that
				$|E^+(v)|-|E^-(v)|\equiv0\pmod3$ for every vertex $v$.
			\end{enumerate}
		\end{lemma}
		
		An orientation satisfying the third condition is called a \emph{modulo $3$-orientation}.
		%\begin{proof}
		%Reducing an integer $3$-flow modulo three preserves nonzero values. In a nowhere-zero $\F$-flow reverse the edges with value $-1$. All values are now one and conservation says $d^+(v)-d^-(v)\equiv0\pmod3$. Conversely, giving every edge of such an orientation the value one yields an $\F$-flow.
		%For the integer lift let $b(v)=(d^+(v)-d^-(v))/3$. The real vector $x_e=1/3$ has $\partial x=b$ and $0\le x_e\le1$. If the edges with $0<x_e<1$ form a nonempty forest, a leaf of a nontrivial component is incident with just one fractional edge. Its boundary cannot be an integer, contrary to $\partial x=b$. Hence while fractional edges remain they contain an undirected cycle. Traverse the cycle, adding $\varepsilon$ on edges in the direction of traversal and subtracting it on the other edges. All boundaries are preserved. Increase $\varepsilon$ until the first edge value reaches zero or one. This operation decreases the number of fractional edges and preserves the bounds. Repetition gives $x_e\in\{0,1\}$ for every $e$. Now $f_e=1-3x_e$ takes values in $\{1,-2\}$ and has integer boundary $d^+(v)-d^-(v)-3b(v)=0$ at $v$. The same argument admits cycles of two parallel edges.
		%\end{proof}
		The following lemma will show that several of the families used in the
		necessity proof have no nowhere-zero $3$-flow.
		
		\begin{lemma}\label{fnd:degree-three}
			In a modulo $3$-orientation, every vertex of degree $3$ is a source or a
			sink. Thus a graph admits no nowhere-zero $3$-flow if the subgraph induced by its
			vertices of degree $3$ contains an odd cycle.
		\end{lemma}
		
		\begin{proof}
			For any vertex $v$ of degree $3$, the possible values of $|E^+(v)|-|E^-(v)|$ are
			$-3,-1,1,3$.
			Only $-3$ and $3$ are divisible by $3$, so all three
			incident edges are directed towards vertex $v$ or all three are directed
			away from $v$. If there exists a  3-vertex $u$ with $uv\in E(G)$,
			then $u,v$ cannot both be sources or both
			be sinks.
			Thus sources and sinks must alternate along every cycle of
			vertices of degree $3$. This is impossible on an odd cycle.
			By \Cref{fnd:lift-integer}, the graph has no nowhere-zero $3$-flow.
		\end{proof}

		\subsection{Counterexample graph families}\label{sec:counterexamples}

\begin{figure}[!htbp]
			\centering
			\begin{tikzpicture}[
				font=\small, text=black, line cap=round, line join=round,
				vertex/.style={circle,fill=black,draw=black,line width=.65pt,
					inner sep=0pt,minimum size=4.8pt},
				edge/.style={draw=black,line width=.95pt},
				lab/.style={font=\footnotesize,inner sep=2pt},
				note/.style={font=\footnotesize},
				brace line/.style={edge,decorate,decoration={brace,mirror,amplitude=4pt}}]
				\newcommand{\fampt}[2]{\node[vertex] (#1) at (#2) {};}
				\newcommand{\famlab}[3]{\node[lab,#2] at (#1) {$#3$};}
				\newcommand{\famtitle}[2]{\node at (0,-1.30) {$G_{#1}$, $#2$};}
				\newcommand{\famrow}[2]{%
					\fampt{xf}{-#1,0}\fampt{xl}{#1,0}
					\famlab{xf}{below,yshift=-2pt}{x_1}
					\famlab{xl}{below,yshift=-2pt}{x_{#2}}
					\node at (0,0) {$\cdots$};
					\draw[brace line] (-#1,-.53)--(#1,-.53);
					\node[note] at (0,-.84) {$X=#2K_1$};}
				
				% G_1
				\begin{scope}[shift={(-5,0)},name prefix=g1-]
					\foreach \v/\xx in {c/-1.18,a/0,b/1.18}{
						\fampt{\v}{\xx,1.55}
						\famlab{\v}{above,yshift=2pt}{\v}}
					\famrow{1.18}{m}
					\draw[edge] (a)--(b);
					\foreach \v in {a,b,c}{\draw[edge] (\v)--(xf) (\v)--(xl);}
					\famtitle{1}{m\ge3}
				\end{scope}
				
				% G_2
				\begin{scope}[shift={(0,0)},name prefix=g2-]
					\draw[black,line width=.48pt,dash pattern=on 2.1pt off 1.6pt,
					rounded corners=2pt] (-1.67,-.95) rectangle (1.67,.98);
					\foreach \v/\xx in {a/-1.30,b/0,c/1.30}
					{\fampt{\v}{\xx,.76}}
					\fampt{xf}{-1.30,-.50}  \fampt{xl}{1.30,-.50}
					\fampt{u}{-.65,1.55} \fampt{v}{.65,1.55}
					
					\foreach \p in {a,b,c}{\draw[edge] (\p)--(xf) (\p)--(xl);}
					\draw[edge] (a)--(u)--(v)--(c) (u)--(b)--(v);
					
					\famlab{a}{left=1pt}{a}  \famlab{c}{right=1pt}{c}
					\famlab{b}{below=1pt}{b}
					\foreach \p in {u,v}{\famlab{\p}{above,yshift=2pt}{\p}}
					\famlab{xf}{below=2pt}{x_1} \famlab{xl}{below=2pt}{x_m}
					\node at (0,-.50) {$\cdots$};
					\node[note] at (0,-.74) {$K_{3,m}$};
					\famtitle{2}{m\ge3}
				\end{scope}
				
				% G_3
				\begin{scope}[shift={(5,0)},name prefix=g3-]
					\foreach \col/\xx in {l/-1.26,m/0,r/1.26}{
						\foreach \tier/\yy/\tip in {t/1.52/1.06,b/.10/.56}{
							\fampt{\tier\col L}{{\xx-.26},\yy}
							\fampt{\tier\col R}{{\xx+.26},\yy}
							\fampt{\tier\col M}{\xx,\tip}
							\draw[edge] (\tier\col L)--(\tier\col R)--(\tier\col M)--(\tier\col L);}
						\draw[edge] (t\col M)--(b\col M);}
					\foreach \tier/\yy/\outer in {t/1.52/2.26,b/.10/-.62}{
						\draw[edge] (\tier lR)--(\tier mL)
						(\tier mR)--(.40,\yy) (.86,\yy)--(\tier rL);
						\node at (.63,\yy) {$\cdots$};
						\draw[edge] (\tier lL) .. controls (-1.89,\outer) and (1.89,\outer)
						.. (\tier rR);}
					\draw[brace line] (-1.52,-.59)--(1.52,-.59);
					\node[note] at (0,-.89) {$m$ columns};
					\famtitle{3}{m\ge3}
				\end{scope}
				
				% G_4
				\begin{scope}[shift={(-5,-4.60)},name prefix=g4-]
					\foreach \v/\xx in {c/-1.58,a/-.52,b/.52,d/1.58}
					{\fampt{\v}{\xx,1.10}}
					\foreach \v/\xx in {uf/-1.58,ul/-.65,vf/.65,vl/1.58}
					{\fampt{\v}{\xx,-.23}}
					\fampt{w}{0,2.28}
					
					\foreach \v in {a,b,c}{\draw[edge] (uf)--(\v) (ul)--(\v);}
					\foreach \v in {a,b,d}{\draw[edge] (vf)--(\v) (vl)--(\v);}
					\draw[edge] (w)--(a) (w)--(c) (w)--(d);
					
					\famlab{c}{left=2pt}{c}        \famlab{d}{right=2pt}{d}
					\famlab{a}{above left=1pt}{a}  \famlab{b}{above=1pt}{b}
					\famlab{w}{above,yshift=2pt}{w}
					\famlab{uf}{left=2pt}{u_1}  \famlab{ul}{right=2pt}{u_m}
					\famlab{vf}{left=2pt}{v_1}  \famlab{vl}{right=2pt}{v_m}
					\foreach \l/\r in {-1.58/-.65,.65/1.58}{
						\node at ({(\l+\r)/2},-.23) {$\cdots$};
						\draw[brace line] (\l,-.39)--(\r,-.39);
						\node[note] at ({(\l+\r)/2},-.72) {$mK_1$};}
					\famtitle{4}{m\ge3}
				\end{scope}
				
				% G_5
				\begin{scope}[shift={(0,-4.60)},name prefix=g5-]
					\foreach \v/\angle in {xf/0,a/45,b/90,c/135,d/180,e/225,f/270,g/315}
					{\fampt{\v}{{-.46+1.20*cos(\angle)},{.97+1.20*sin(\angle)}}}
					\fampt{xl}{1.86,.97}
					\draw[black,line width=.48pt,dash pattern=on 2.1pt off 1.6pt,
					rounded corners=2pt] (.54,.71) rectangle (2.20,1.45);
					
					\draw[edge] (xf)--(a)--(b)--(c)--(d)--(e)--(f)--(g)--(xf);
					\draw[edge] (xf)--(d) (a)--(e) (b)--(f) (c)--(g);
					\draw[edge] (a)--(xl)--(g);
					\draw[edge] (d) .. controls (-1.98,-1.28) and (1.86,-1.28) .. (xl);
					
					\famlab{a}{above right=2pt}{a} \famlab{b}{above=2pt}{b}
					\famlab{c}{above left=2pt}{c}  \famlab{d}{left=2pt}{d}
					\node[lab] at (-1.25,.46) {$e$};
					\node[lab] at (-.22,-.42) {$f$};
					\famlab{g}{below right=2pt}{g}
					\node[lab] at (.91,1.17) {$x_1$};
					\node[lab] at (1.91,1.20) {$x_m$};
					\node at (1.30,.97) {$\cdots$};
					\node[note] at (-.15,1.68) {$C_8$};
					\node[note,anchor=south east,inner sep=1pt] at (2.20,1.71) {$X=mK_1$};
					\famtitle{5}{m\ge1}
				\end{scope}
				
				% G_6
				\begin{scope}[shift={(5,-4.60)},name prefix=g6-]
					\fampt{y}{-.74,2.24} \fampt{x}{.74,2.24}
					\foreach \v/\xx/\yy in {uf/-1.65/.58,wf/-1.08/.87,us/-.50/1.01,
						wp/.50/1.01,ul/1.08/.87,wl/1.65/.58}
					{\fampt{\v}{\xx,\yy}}
					
					\draw[edge] (uf)--(wf)--(us)--(-.24,1.01)
					(.24,1.01)--(wp)--(ul)--(wl)
					.. controls (1.65,-1.03) and (-1.65,-1.03) .. (uf);
					\node at (0,1.01) {$\cdots$};
					\draw[edge] (x)--(y);
					\foreach \v in {wf,wp,wl}{\draw[edge] (x)--(\v);}
					\foreach \v in {uf,us,ul}{\draw[edge] (y)--(\v);}
					
					\famlab{x}{above=2pt}{x} \famlab{y}{above=2pt}{y}
					\famlab{uf}{left=2pt}{u_1} \famlab{wl}{right=2pt}{w_{3m}}
					\famlab{wf}{below=2pt}{w_1} \famlab{us}{below=2pt}{u_2}
					\node[lab] at (.41,.70) {$w_{3m-1}$};
					\node[lab] at (1.20,.55) {$u_{3m}$};
					\node[note] at (0,-.19) {$C_{6m}$};
					\famtitle{6}{m\ge1}
				\end{scope}
				
				% G_7
				\begin{scope}[shift={(-5,-8.90)},name prefix=g7-]
					\draw[edge] (0,-.20) ellipse [x radius=1.80cm,y radius=.66cm];
					\fampt{s}{-.98,1.68}
					\fampt{t}{.98,1.68}
					\fampt{d}{0,1.27}
					\fampt{z}{0,.46}
					\draw[edge] (s)--(t)--(z)--(s)
					(d)--(s) (d)--(t) (d)--(z);
					\node[lab,anchor=west] at (.22,.62) {$z$};
					\node at (0,-.48) {$K_m$};
					\famtitle{7}{m\ge4}
				\end{scope}
				
				% G_8
				\begin{scope}[shift={(0,-8.90)},name prefix=g8-]
					\draw[edge] (0,-.20) ellipse [x radius=1.80cm,y radius=.66cm];
					\foreach \v/\xx/\yy in {a/-.98/1.68,b/0/1.13,c/.98/1.68}{
						\fampt{\v}{\xx,\yy}\fampt{q\v}{\xx,.05}
						\draw[edge] (\v)--(q\v);}
					\draw[edge] (a)--(b)--(c)--(a);
					\famlab{a}{above left}{a}\famlab{c}{above right}{c}
					\node[lab,anchor=west] at (.20,1.00) {$b$};
					\node at (0,-.48) {$K_m$};
					\famtitle{8}{m\ge3}
				\end{scope}
				
				% G_9
				\begin{scope}[shift={(5,-8.90)},name prefix=g9-]
					\draw[edge] (0,-.20) ellipse [x radius=1.80cm,y radius=.66cm];
					\foreach \i/\xx in {1/-1.30,2/-.65,3/0,4/.65,5/1.30}{
						\fampt{v\i}{\xx,1.41}\fampt{q\i}{\xx,.05}
						\draw[edge] (v\i)--(q\i);}
					\draw[edge] (v1)--(v2)--(v3)--(v4)--(v5)
					(v1) .. controls (-.80,1.93) and (.80,1.93) .. (v5);
					\node[note] at (0,2.03) {$C_5$};
					\node at (0,-.48) {$K_m$};
					\famtitle{9}{m\ge5}
				\end{scope}
			\end{tikzpicture}
			\caption{Some classes of $3$-edge-connected graphs without nowhere-zero $3$-flow.}
			\label{fig:counterexample-families}
		\end{figure}
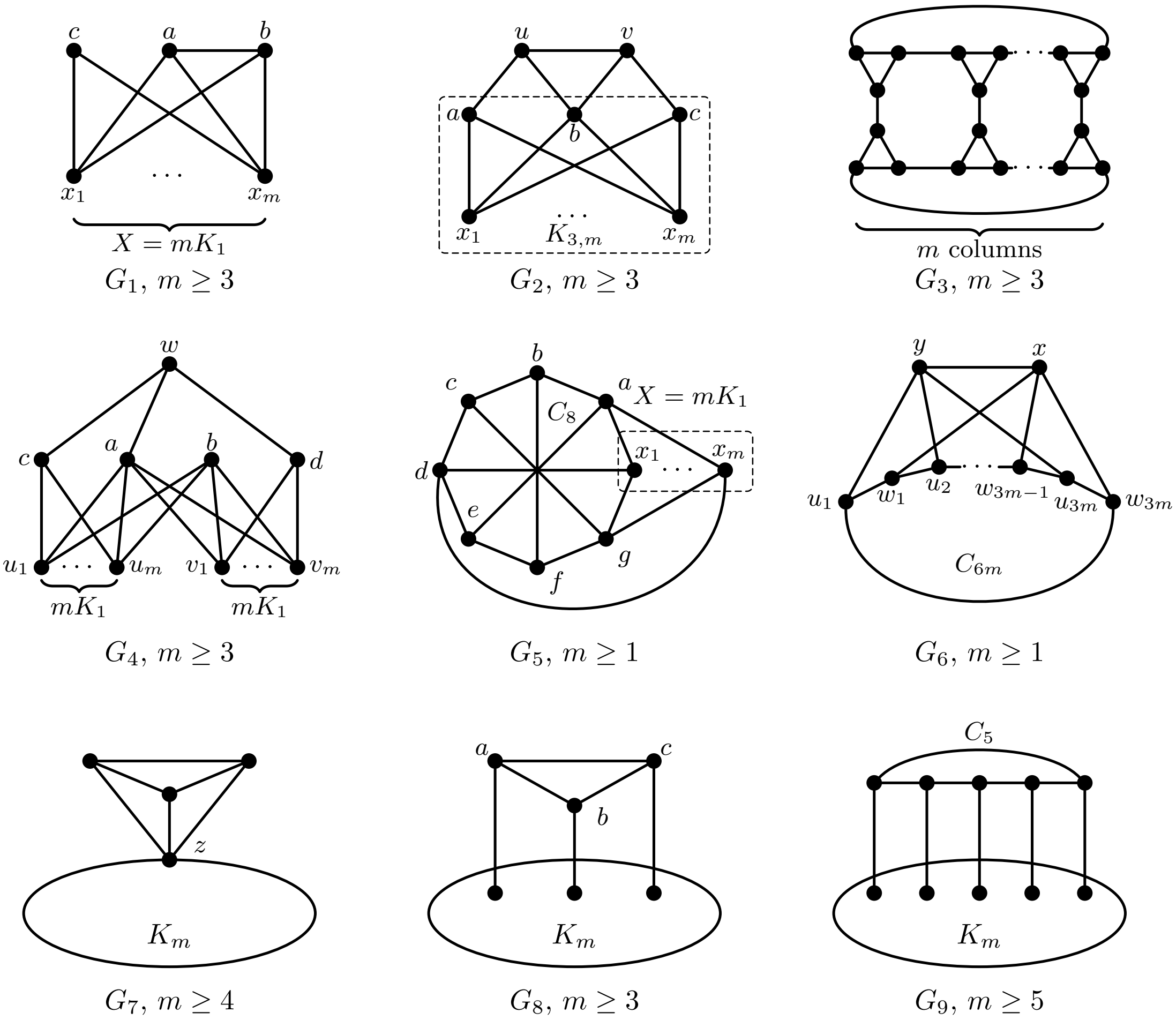

		We denote the ten families by $G_1,\ldots,G_{10}$.
		The first nine are shown in \Cref{fig:counterexample-families}.
		
		%In $G_{11}$, a cut with a cycle on each side has size at least five. If one side of a cut induces a forest on $t$ vertices with $c$ components, then the cut has size $3t-2(t-c)=t+2c\ge3$, since $G_{11}$ is cubic. Thus $G_{11}$ is $3$-edge-connected.

		\Needspace{3\baselineskip}
		\medskip\noindent$\bullet$ $G_1=(K_2\cup K_1)\vee mK_1$ for $m\ge3$. Let $a,b,c$ be the vertices in the first factor, with $ab$ its only edge,
		and let $X$ be the independent set in the other factor.
		
		\Needspace{3\baselineskip}
		\medskip\noindent$\bullet$ $G_2$ is the graph obtained from a complete bipartite graph $K_{3,m}$ with parts $\{a,b,c\}$ and $X$, where $|X|=m\ge3$, by adding two vertices $u,v$ and the edges $ua,ub,uv,vb,vc$.
		
		\Needspace{3\baselineskip}
		\medskip\noindent$\bullet$ $G_3$ is the graph obtained from a prism on two $m$-cycles (two disjoint $m$-cycles joined by a perfect matching), $m\ge3$, by replacing each vertex with a triangle and attaching its three incident edges to distinct vertices of the triangle.
		
		\Needspace{3\baselineskip}
		\medskip\noindent$\bullet$ $G_4$ is the graph obtained from four independent
		vertices $a,b,c,d$ by adding an independent set $X$ of $2m+1$ vertices,
		where $m\ge3$. Join $m$ vertices of $X$ to $a,b,c$, another $m$ to
		$a,b,d$, and the remaining vertex $w$ to $a,c,d$.
		
		\Needspace{3\baselineskip}
		\medskip\noindent$\bullet$ $G_5$ is the graph obtained from the
		$8$-cycle $xabcdefgx$ by adding an edge between each pair of
		antipodal vertices and then replacing $x$ by an independent set
		$X=\{x_1,\ldots,x_m\}$, where $m\ge1$. Each vertex of $X$ is joined
		to $a,d,g$.
		When $m=1$, the labels $x_1$ and $x_m$ in \Cref{fig:counterexample-families}
		denote the same vertex.
		
		\Needspace{3\baselineskip}
		\medskip\noindent$\bullet$ $G_6$ is the graph obtained from an even
		cycle $C_{6m}$ $(m\ge1)$ with partite sets $U,W$ by adding two adjacent
		vertices $x,y$, joining $x$ to every vertex of $W$, and joining $y$ to
		every vertex of $U$. In \Cref{fig:counterexample-families} the cycle is
		$u_1w_1u_2w_2\cdots u_{3m}w_{3m}u_1$, with $u_i\in U$ and $w_i\in W$.
		
		\Needspace{3\baselineskip}
		\medskip\noindent$\bullet$ $G_7$ is the graph obtained by identifying one vertex of $K_4$ with one vertex of $K_m$, where $m\ge4$. Let $z$ be their common vertex.
		
		\Needspace{3\baselineskip}
		\medskip\noindent$\bullet$ $G_8$ is the graph obtained from a clique $K_m$ $(m\ge3)$ and a triangle $abc$, joined by three edges with pairwise distinct endvertices.
		
		\Needspace{3\baselineskip}
		\medskip\noindent$\bullet$ $G_9$ is the graph obtained from a clique $K_m$ $(m\ge5)$ and a cycle $C_5$, joined by five edges with pairwise distinct endvertices.
		
		\Needspace{4\baselineskip}
		\medskip\noindent$\bullet$ $G_{10}$ is a cyclically $5$-edge-connected
		snark of girth at least $2h+3$, where $h\ge3$ is an integer.
		Such a graph exists for each $h$ by Kochol~\cite{Kochol1996}, and its
		order is at least $2h+3$.
		
		Here a \emph{snark} is a connected bridgeless cubic graph that has no
		proper $3$-edge-coloring. A connected graph is \emph{cyclically
			$k$-edge-connected} if deleting fewer than $k$ edges cannot leave two	components that both contain a cycle.  
		%Since $G_{10}$ is cubic and cyclically $5$-edge-connected, it is $3$-edge-connected. 
		
		Each family contains graphs of arbitrarily
		large order.
	\begin{lemma}\label{lem:counterexamples}
			All graphs of types $G_1,\cdots, G_{10}$  are  $3$-edge-connected and  have no
			nowhere-zero $3$-flow. 
		\end{lemma}
		
		\begin{proof}
			It is easy to see from \Cref{fig:counterexample-families} that
			$G_1,\ldots,G_9$ are $3$-edge-connected.
			Since $G_{10}$ is cyclically $5$-edge-connected, an edge cut of
			size at most two would leave a forest on one side. If this forest
			has $t$ vertices and $c$ components, then the cut has size
			$3t-2(t-c)=t+2c\ge3$, a contradiction.
			
			We now show that none of these graphs admits a nowhere-zero $3$-flow.
			Suppose that a graph of type $G_1,G_2,G_4$ or $G_5$ has
			a modulo $3$-orientation. In $G_1,G_2$ and $G_4$, let $X'$ be the
			$m$ vertices in the construction adjacent to $a,b,c$, and in $G_5$
			let $X'=X$. Put $A=\{a,b,c\}$ in the first three cases and
			$A=\{a,d,g\}$ in the last case. Since each vertex of $X'$ has degree
			three, it is a source or a sink by \Cref{fnd:degree-three}. Its three
			edges contribute the same value to $|E^+|-|E^-|$ at the three vertices
			of $A$. Hence the contributions from the remaining edges at these
			three vertices must also be equal modulo three.
			
			For $G_1$, the only remaining edge is $ab$. For $G_2$, the adjacent
			vertices $u,v$ have degree three, so one is a source and the other a
			sink. Their contributions at $b$ cancel, whereas the contribution at
			$a$ is nonzero. For $G_4$, the vertices $a,b$ have the same neighbors
			except that $a$ is also adjacent to $w$. Thus their contributions
			differ by the nonzero contribution of $aw$.
			For $G_5$, the vertices of the path $cbfe$ have degree three and
			alternate between sources and sinks. The contributions at $d$ from
			$c,e$ cancel, whereas those at $a$ from $b,e$ are equal and have
			nonzero sum. In each case we have a contradiction.
			
			In a modulo $3$-orientation of $G_6$ the vertices of the
			cycle, all of degree three, alternate between sources and sinks.
			Thus the $3m$ edges between $W$ and $x$ all point the same way and
			their total contribution at $x$ is zero modulo three. The only
			remaining edge at $x$ is $xy$, whose contribution is nonzero, a
			contradiction.
			
			In $G_3,G_7,G_8$ and $G_9$, the vertices of degree three
			induce a subgraph containing an odd cycle. Thus \Cref{fnd:degree-three}
			applies.
			
			A cubic bipartite graph has a perfect matching by Hall's theorem. Deleting
			the matching leaves disjoint even cycles, so the graph has a proper
			$3$-edge-coloring. Since a snark has no proper $3$-edge-coloring,
			each graph of type $G_{10}$ contains an odd cycle. It is cubic, so
			\Cref{fnd:degree-three} shows that it has no nowhere-zero $3$-flow.
		\end{proof}

		\Needspace{8\baselineskip}
		\subsection{\texorpdfstring{Proof of necessity in \Cref{thm:single}}{Proof of necessity}}

		%We first prove \Cref{thm:single}.
		
		%	\medskip\noindent\textbf{The sufficiency part.} 	If $H=P_3$ or $H=K_2\cup K_1$, then \Cref{cor:basic_1} gives a nowhere-zero	$3$-flow for every $3$-edge-connected $H$-free graph of order at least 	five. Since $|V(H)|\ge3$, these are the only graphs in the statement that	are induced in $P_3$ or $K_2\cup K_1$. Thus $n_0=5$ suffices.\qed
		
		%\medskip\noindent\textbf{The necessity part.} Conversely, let $n_0$ be such that every $3$-edge-connected $H$-free
		Let $n_0$ be such that every $3$-edge-connected $H$-free
		graph of order at least $n_0$ has a nowhere-zero $3$-flow. By
		\Cref{lem:counterexamples}, every graph of order
		at least $n_0$ in any of the families $G_1,\ldots,G_{10}$ contains
		$H$ as an induced subgraph. 
		Choose 
		$G_1,G_4$ and $G_7$ of order at least $n_0$.  Since $G_4$ is $K_3$-free,
		 $H$ is $K_3$-free. As $\alpha(G_7)\le 2$, we have  that the $K_3$-free induced subgraph in each graph of type $G_7$ of order at least
		three is $P_3$, $K_1\cup K_2$ or $2K_2$. Since all graphs of type $G_1$ are $2K_2$-free,
		we have that $H=P_3$ or $H=K_1\cup K_2$. This completes the necessity part of
		\Cref{thm:single}.\qed

		\Needspace{5\baselineskip}
		\subsection{\texorpdfstring{Proof of necessity in \Cref{thm:main}}{Proof of  the forbidden-pair  theorem}}%\label{nec:section-2}
		
		%\medskip\noindent\textbf{The sufficiency part.}
		%For \Cref{case:claw}, apply \Cref{thm:claw-triangles}, since every $3$-edge-connected graph is connected and has minimum degree at least three. For \Cref{case:$Z_1$}, the forest $S_{1,1,3}$ is covered by \Cref{thm:fork}. The graphs $K_{1,3}\cup 2K_1$ and $P_3\cup sK_1$ are covered by \Cref{thm:path-isolates}. In each case \Cref{cor:basic_2} allows us to pass from $K_3$ to $Z_1$. \Cref{two:positive} gives \Cref{case:twok}. Finally, parts (i), (ii), and (iii) of \Cref{thm:independent} give \Cref{thm:case4}, \Cref{thm:case5}, and \Cref{thm:case6}, respectively. \qed
		
		%\medskip\noindent\textbf{The necessity part.}
		For necessity, let $S$ and $T$ be graphs of order at least three other
		than $P_3$ and $K_1\cup K_2$. Choose $h\ge 3$ such that $2h+3> max\{n_0, |V(S)|, V(T)|\}$ and take $G_{10}$ to have girth at least $2h+3$. Let $n_0$ be such that every
		$3$-edge-connected $\{S,T\}$-free graph of order at least $n_0$ has a
		nowhere-zero $3$-flow. 
		For $1\le i\le10$, take $G_i$ of order at least $n_0$ as in \Cref{sec:counterexamples}.
		%By \Cref{lem:counterexamples}, each $G_i$ contains either $S$ or $T$ as an induced subgraph.
		Then all graphs of types $G_i$ 
		%$G_i, i = 1,..., 10$ (See \Cref{sec:counterexamples}), 
		of order large enough contain either $S$ or $T$ as an induced subgraph.

		By symmetry, we may assume that $T$ is an induced subgraph of $G_7$.
		To determine the possible structures of $T$, we first consider the
		induced subgraphs of $G_7$. Recall that
		$G_7=K_1\vee(K_3\cup K_{m-1})$. If $T$ is connected, then it either
		lies in one of the two complete graphs $K_4$ and $K_m$ or contains
		their common vertex together with at least one other vertex from
		each of them. Thus $T=K_r$ or $T=K_1\vee(K_p\cup K_q)$.
		If $T$ is disconnected, then it contains no common vertex of
		$K_4$ and $K_m$ and hence $T=K_p\cup K_q$, where $r\ge3$,
		$1\le p\le3$ and $1\le q\le m-1$. It follows that if $T$ is
		$K_3$-free, then $T=P_3$, $K_1\cup K_2$ or $2K_2$.
		Since $T$ is neither $P_3$ nor $K_1\cup K_2$, either $T=2K_2$
		or $T$ contains a triangle. We consider the following two cases.

		\Needspace{4\baselineskip}
		\medskip\noindent\textit{Case 1. $T=2K_2$.}
		
		Notice that all graphs of types $G_1$ and $G_2$ are $2K_2$-free. Then they must contain $S$ as an induced subgraph.  Since  every graph of type $G_2$  contains exactly one $K_3$, $G_2$ is $K_4^-$-free. Then $S$ is $K_4^-$-free. Now consider $S$ as an induced subgraph of all graphs of type $G_1$. 
		Since
		$S\ne K_1\cup K_2$, $S$ is one of the following graphs
		\(
		qK_1,K_{1,q}, K_{2,q},
		K_2\vee qK_1,(K_1\cup K_2)\vee qK_1
		\) 
		for some integer $q\ge1$.
		
		If $S$ is $K_3$-free, then $S=qK_1$, $K_{1,q}$ or $K_{2,q}$.
		Thus $S$ is an induced subgraph of $K_{2,t}$ for some $t\ge2$,
		giving \Cref{case:twok}. 
		If $S$ contains a triangle, then $S=K_2\vee qK_1$ or
		$S=(K_1\cup K_2)\vee qK_1$. Since $S$ is $K_4^-$-free, $q=1$ and thus $S=K_3$ or $S=Z_1$.
		Since $2K_2$ is an induced subgraph of $\fork$ and $K_3$ is an induced subgraph of $Z_1$,
		we have \Cref{case:$Z_1$}.

		\Needspace{4\baselineskip}
		\medskip\noindent\textit{Case 2. $T$ contains a triangle.}
		
		Since all graphs of types $G_4,G_5,G_6$ and $G_{10}$ are $K_3$-free,
		they must contain $S$ as an induced subgraph. Since $G_{10}$ is
		cubic and has girth greater than $|V(S)|$, $S$ is a forest of
		maximum degree at most three.  
		We consider the following three subcases.

		\medskip\noindent\textit{Subcase 2.1. $S$ is independent.}
		
		Let $S=rK_1$ with $r\ge3$. Since $\alpha(G_7)=\alpha(G_8)=2$,
		$T$ is an induced subgraph of both $G_7$ and $G_8$.
		As $T$ contains a triangle, it follows from
		$G_7=K_1\vee(K_3\cup K_{m-1})$ that 
		\[
T=
\begin{cases}
		%\begin{array}{ll}
			K_b\ (b\ge3)\ \text{or}\ K_1\vee(K_p\cup K_q)\ (q\ge2,\ p\le q)
			& \text{if $T$ is connected},\\
			K_p\cup K_a\ (a\ge3)
			& \text{if $T$ is disconnected},
	%	\end{array}
    \end{cases}
		\]
		where $1\le p\le3$.
		
		Suppose first that $T$ is connected. Then $T=K_b$ or
		$T=K_1\vee(K_p\cup K_q)$. Since any two triangles of $G_8$
		with a common vertex lie in the same clique, $G_8$ is
		$(K_1\vee 2K_2)$-free, and hence $T$ is $(K_1\vee 2K_2)$-free.
		Thus, if $T=K_1\vee(K_p\cup K_q)$,
		then $p=1$ and hence
		\(T=K_1\vee(K_1\cup K_q)=L_{q+1}.\)
		Therefore, $T=K_b$ or $T=L_b$ for some $b\ge3$. Since $K_b$
		is an induced subgraph of $L_b$, we have \Cref{thm:case6}.
		
		Suppose now that $T$ is disconnected. Then $T=K_p\cup K_a$ with
		$1\le p\le3\le a$.
		If $r=3$, then $\{S,T\}\preceq\{3K_1,K_3\cup K_a\}$, giving
		\Cref{thm:case4}.
		
		It remains to consider $r\ge4$. We claim that in this case $p\le2$.
		Since $\alpha(G_9)\le3$,  each graph of type $G_9$ is $S$-free and hence contains $T$
		as an induced subgraph. If $p\ge3$, then $T$ contains $2K_3$ as an
		induced subgraph, a contradiction since all triangles in a graph of
		type $G_9$ lie in the same clique. Hence $p\le 2$, and
		$\{S,T\}\preceq\{rK_1,K_2\cup K_a\}$ with $a\ge 2$, giving
		\Cref{thm:case5}.

		\Needspace{4\baselineskip}
		\medskip\noindent\textit{Subcase 2.2. $S$ is a star.}

		Since $\Delta(S)\le3$ and $S\ne P_3$, we have $S=\claw$.
		All graphs of types $G_3,\ G_7$ and $G_8$ are $\claw$-free. Then they must contain $T$ as an induced subgraph.
		Applying the argument of Subcase~2.1 to $G_7$ and $G_8$,
		we have
		\(T=K_b, L_b\ \text{or}\ K_p\cup K_q, \text{where}\
		b,q\ge3\ \text{and}\ 1\le p\le3.
		\)
		Since every graph of type $G_3$ is $K_4$-free,  $T$ is $K_4$-free. Thus, if $T$ is connected,
		then $T=K_3$ or $T=L_3=Z_1$, giving \Cref{case:$Z_1$}.
		If $T$ is disconnected, then $T=K_p\cup K_3$ with $1\le p\le3$,
		giving \Cref{case:claw}.
		
		\Needspace{4\baselineskip}
		\medskip\noindent\textit{Subcase 2.3. $S$ is neither independent nor a star.}
		
		Suppose that $S$ is an induced subgraph of $G_1$. Then $S$ is one of the following graphs
		\(qK_1,K_{1,q}, K_{2,q},
		K_2\vee qK_1,(K_1\cup K_2)\vee qK_1\) 
		for some integer $q\ge1$. Since  $S$ is a forest of maximum degree at most three,  %of maximum degree at most three  is neither independent nor a star, $S=K_{2,q}$ with $q\ge2$. 
		$S=qK_1$ or $S=K_{1,q}$ with $q\le3$, which contradicts  the assumption that $S$ is neither independent nor a star. 
		%$S=K_{2,q}$ with $q\ge2$ by the description in Case~1 would give $S=K_{2,q}$ with $q\ge2$,  contrary to the fact that $S$ is a forest. 
		Thus $T$ is an induced subgraph of $G_1$. 
		Since $T$ contains a triangle, $T=
		K_2\vee qK_1$ or $T=(K_1\cup K_2)\vee qK_1
		\) for some integer $q\ge1$. 
		Since all graphs of type $G_7$ are $K_4^-$-free, $q=1$. It follows that  $T=K_3$ or $T=Z_1$.
		It remains to determine $S$. 
		
		%Since $T$ is an induced subgraph of $Z_1$, it remains to show that $S$ is an induced subgraph of $\fork$, $\claw\cup 2K_1$ or $P_3\cup sK_1$ for some $s\ge1$.
		
		% Consider $S$ as an induced subgraph of $G_4$. Let $A$ and $B$ be the sets of vertices of $S$ in the parts of $G_4$ of orders four and $2m+1$, respectively. Since $S$ has an edge, both $A$ and $B$ are nonempty, then each vertex of $B$ is adjacent to all but at most one vertex of $A$.
		
		Consider $S$ as an induced subgraph of $G_4$. Let $k$ and $\ell$
		be the numbers of vertices of $S$ in $\{a,b,c,d\}$ and $X$,
		respectively. Since $S$ is not independent, $k,\ell\ge1$.
		As each vertex of $X$ is adjacent to three of $a,b,c,d$, we have
		\(d_S(v)\ge k-1\ \text{for every }v\in V(S)\cap X.
		\)
		
		Suppose first that $S$ has $s\ge1$ isolated vertices, one of
		which is $v$. If $v\in X$, then $k=1$. If $v\in\{a,b,c,d\}$,
		then $d_S(x)=k-1$ for every $x\in V(S)\cap X$. In either case,
		deleting the isolated vertices of $S$ leaves a complete bipartite
		graph $H$. Since $S$ is a forest with $\Delta(S)\le3$, $H\cong K_{1,q}$ for $1\le q\le 3$, it follows that 
		\(S=K_2\cup sK_1,\ P_3\cup sK_1\ \text{or}\ 
		\claw\cup sK_1
		\)
		for some $s\ge1$. 
		%Since $K_2\cup sK_1$ is an induced subgraphs of $P_3\cup sK_1$, we have that $\{S,T\}\preceq \{Z_1, P_3\cup sK_1\}$ for some integer $s\ge1$. %. In the last case, 
		Since all graphs of type $G_5$ are $\claw\cup 3K_1$-free, $\claw\cup sK_1$ requires $s\le2$. Then $S$ is an induced subgraph of
		$\claw \cup 2K_1$, giving $\{S,T\}\preceq \{Z_1, \claw\cup 2K_1\}$. 
		Since $K_2\cup sK_1$ is an induced subgraph of $P_3\cup sK_1$, we have that  $S$ is an induced subgraph of $P_3\cup sK_1$
		or $\claw\cup 2K_1$, giving \Cref{case:$Z_1$}.

		Suppose now that $S$ has no isolated vertex. Since $S$ is not
		a star, $k,\ell\ge2$. As $S$ is a forest, we have
		\( (k-1)\ell\le\sum_{v\in V(S)\cap X}d_S(v)=|E(S)|\le k+\ell-1.
		\)
		Thus $(k-2)(\ell-1)\le1$. 
		
		If $k\ge3$, then $k=3$ and $\ell=2$.
		In this case, $|E(S)|=4=|V(S)|-1$, so $S$ is a tree.
		Since $d_S(v)\ge2$ for every $v\in V(S)\cap X$ and
		\(\sum_{v\in V(S)\cap X}d_S(v)=4,
		\)
		both vertices of $S$ in $X$ have degree two.
		Moreover, $d_S(v)\le\ell=2$ for every $v\in V(S)\setminus X$.
		Thus $\Delta(S)=2$ and hence $S=P_5$, which is an induced
		subgraph of $\fork$, giving \Cref{case:$Z_1$}. 
		It remains to consider $k=2$. Let $u,v$ be the two vertices of $S$ 
		in $\{a,b,c,d\}$ with $d_S(u)\le d_S(v)$.  Now consider whether $S$ is connected or not.
		
		If $S$ is connected, then $S$ is a tree. It follows that $u$ and $v$ have
		exactly one common neighbor in $S$, and all the other vertices
		of $S$ in $X$ are leaves. Since all
		graphs of type $G_5$ are
		$2P_3$-free, $S$ is $2P_3$-free. If $d_S(u)=d_S(v)=3$, then %deleting their common neighbor gives 
		$S$ contains an induced subgraph $2P_3$, a contradiction. Hence
		$d_S(u)\le2$. Since $S\ne P_3$ and $\Delta(S)\le3$, we determine $S$ by considering the values of $d_{S}(u)$ and $d_{S}(v)$ as follows.
		\[
		\begin{array}{c|cccc}
			(d_S(u),d_S(v)) & (1,2) & (1,3) & (2,2) & (2,3)\\ \hline
			S & P_4 & S_{1,1,2} & P_5 & \fork
		\end{array}	\]
%If $d_S(u)=1$ and $d_S(v)=2$, then $S=P_4$. If $d_S(u)=1$ and $d_S(v)=3$, then $S=S_{1,1,2}$. If $d_S(u)=d_S(v)=2$, then $S=P_5$. If $d_S(u)=2$ and $d_S(v)=3$, then $S=\fork$ 
	Since $P_4,\ S_{1,1,2},\ P_5 $ are induced subgraphs of $\fork$, we have \Cref{case:$Z_1$}.

		If $S$ is disconnected, then $N_S(u)\cap N_S(v)=\varnothing$,
		and hence
		\( S=K_{1,d_S(u)}\cup K_{1,d_S(v)}.
		\) 
		Since all graphs of type $G_6$ are $\claw\cup K_2$-free, we have that $d_S(u)\le d_S(v)\le2$. 
		%If $d_S(v)=3$, then $S$ contains an induced $\claw\cup K_2$, 
		%and so does $G_6$. Since $C_{6m}$ is $\claw$-free, the claw contains one of the two added vertices, say $z$. Both endvertices of the $K_2$ lie outside $N_{G_6}[z]$, whereas $G_6-N_{G_6}[z]=3mK_1$, a contradiction.  Thus $d_S(v)\le2$.
		Since all
		graphs of type $G_5$ are
		$2P_3$-free, $S$ is $2P_3$-free. It follows that  $1=d_S(u)\le d_S(v)\le2$. Hence $S=2K_2$ or
		$S=K_2\cup P_3$, both of which are induced subgraphs of $\fork$. 
		
		In either case, $\{S,T\}\preceq\{Z_1,\fork\}$, giving
		\Cref{case:$Z_1$}. This completes the proof of the necessity part
		of \Cref{thm:main}.\qed

		\section{Preliminaries for the Sufficiency Proof}\label{sec:fnd}
	%	Let $G$ be a graph. We denote the chromatic number of $G$ by 		$\chi(G)$ and the complement of $G$ by $\overline{G}$.
%		The complement $\overline{G}$ is the simple graph on $V(G)$ in 		which two distinct vertices are adjacent if and only if they are 	nonadjacent in $G$. For $S\subseteq V(G)$, let $G[S]$ denote the 		subgraph of $G$ induced by $S$.
		
%		For a vertex $v\in V(G)$, we write $N(v)$ and $d(v)$ for $N_G(v)$ 		and $d_G(v)$, respectively, when the graph is clear from the context.
%		The closed neighborhood of $v$ is defined as $N[v]=N(v)\cup\{v\}$.
%		For $X\subseteq V(G)$, let $N_X(v)=N(v)\cap X$ and
%		$d_X(v)=|N_X(v)|$. 
%		For two disjoint subsets $X,Y\subseteq V(G)$, let $E(X,Y)$ denote
%		the set of edges of $G$ with one end in $X$ and the other in $Y$,		and let $e(X,Y)=|E(X,Y)|$. For $v\in V(G)\setminus Y$, we write	$E(v,Y)=E(\{v\},Y)$ and $e(v,Y)=|E(v,Y)|$.
		
		Let $H$ be a nonempty connected subgraph of $G$. We denote by $G/H$
		the graph obtained from $G$ by \emph{contracting} $H$, that is,
		by deleting all edges of $H$ and identifying all vertices of $H$
		into a single vertex. In particular, contracting an edge amounts
		to deleting the edge and identifying its two ends. In either case,
		we delete all resulting loops and retain parallel edges. 
		Let $v$ be a vertex of degree two with distinct neighbors $u$ and $w$.
		To \emph{suppress} $v$ is to delete $v$ together with its two
		incident edges and add a new edge $uw$. If $u$ and $w$ are already
		adjacent, the new edge is retained as a parallel edge.
		
		We now recall some flow properties that will be used throughout
		the paper. Since both contraction and suppression may produce
		parallel edges, we allow parallel edges in the following results
		on flows. We write $\mathbb Z_3=\{0,1,-1\}$, with arithmetic
		modulo three.

		\subsection{Group connectivity and contraction}
		
%		Recall that we keep parallel edges when forming $G/H$. An edge of		$G$ with both ends in $H$ becomes a loop.		Since loops have boundary zero, deleting them does not affect a flow		on $G/H$. When we extend the flow to $G$, we first give these original	edges nonzero values and then use the $\Z$-connectivity of $H$ to obtain	the required boundary on $H$.
		
	%	Reversing an edge and changing the sign of its value preserves the boundary at both ends, so the chosen reference orientation does not affect group connectivity. Taking the zero boundary gives a nowhere-zero $\mathbb Z_3$-flow. The sum of two nonzero elements of $\mathbb Z_3$ can be any prescribed element, since $1+(-1)=0$, $1+1=-1$ and $(-1)+(-1)=1$. The same holds with any prescribed number of summands at least two, by fixing all but two first. A nonzero element can also be expressed with any positive number of nonzero summands.
		
%		The following theorem summarizes some basic properties and some special graphs from
		%\cite{Tutte1947,Tutte1954,JLPT1992,Lai1999,Lai2000,CLL2001,DeVosXuYu2006,ChenEschenLai2008} 	and their immediate consequences.

		Reversing the orientation of an edge and replacing its value by
		its negative leaves the boundary at each of its ends unchanged.
		Thus $\Z$-connectivity is independent of the choice of the reference orientation. %By taking the prescribed boundary to be identically zero, we see that every $\Z$-connected graph admits a nowhere-zero $\Z$-flow.

		Recall that in forming $G/H$, we retain parallel edges and delete
		all resulting loops. Each edge of $G$ with both ends in $V(H)$
		but not in $E(H)$ becomes a loop upon contraction. Since loops
		contribute zero to the boundary, their deletion does not affect
		the existence of a nowhere-zero flow. To extend a flow from $G/H$
		to $G$, we first assign arbitrary nonzero values to these edges.
		The remaining boundary requirements on $V(H)$ sum to zero by the
		boundary condition at the contracted vertex. Thus, if $H$ is
		$\Z$-connected, we can assign nonzero values to the edges of $H$
		to obtain the required boundary at each vertex of $H$.
		
		We shall also use the fact that every element of $\Z$ can be
		expressed as the sum of any prescribed number $k\ge2$ of nonzero
		elements of $\Z$. Indeed, for $k=2$, this follows from
		$1+(-1)=0$, $1+1=-1$ and $(-1)+(-1)=1$. For $k\ge3$, we may
		choose the first $k-2$ nonzero summands arbitrarily and then
		determine the remaining two. If the prescribed element is nonzero,
		the assertion also holds for $k=1$.
		
		The following theorem collects some basic properties of
		nowhere-zero $3$-flows and $\Z$-connectivity, together with
		some results on special classes of graphs. These results are
		either given in
		\cite{Tutte1947,Tutte1954,JLPT1992,Lai1999,Lai2000,CLL2001,DeVosXuYu2006,ChenEschenLai2008}.
		%or are immediate consequences of the results therein.

		\begin{theorem}\label{fnd:operations}
			Let $G$ be a graph. Each of the following holds.
			\begin{enumerate}[label=\textup{(\arabic*)}]
				\item\emph{(\cite{JLPT1992})}  If $G-e$ is $\Z$-connected for some $e\in E(G)$,
				then $G$ is $\Z$-connected.
				
				\item\emph{(\cite{JLPT1992})} If $G-v$ is $\Z$-connected for some $v\in V(G)$
				with $e(v,G-v)\geq 2$, then $G$ is $\Z$-connected.
				
				%    \item\emph{(\cite{Lai2000})} A cycle $C_n$ is $\Z$-connected if and only if $n=2$.
				
				\item\emph{(\cite{Lai1999,CLL2001})} If $H\subseteq G$, and if both $H$ and $G/H$ are
				$\Z$-connected, then $G$ is $\Z$-connected.
				Moreover, if $H$ is $\Z$-connected and $G/H$ admits a
				nowhere-zero $3$-flow, then $G$ admits a
				nowhere-zero $3$-flow.
				
				\item\emph{(\cite{Tutte1947,Tutte1954})} Suppressing a vertex of degree $2$ with distinct
				neighbors, or subdividing an edge, preserves the existence
				of a nowhere-zero $3$-flow. Suppression is allowed to create
				parallel edges.
				
				\item\emph{(\cite{JLPT1992})} If $G$ is obtained from two vertex-disjoint
				$\Z$-connected graphs $G_1$ and $G_2$ by adding at least
				two edges between them, then $G$ is $\Z$-connected.
				
			\end{enumerate}
		\end{theorem}
		
		\begin{theorem}\label{fnd:special graphs}
			Let $G$ be a graph. Each of the following holds.
			\begin{enumerate}[label=\textup{(\arabic*)}]
				
				\item\emph{(\cite{Lai2000})} A cycle $C_n$ is $\Z$-connected if and only if $n=2$.

				\item\emph{(\cite{JLPT1992,Lai2000})} Both $K_5^-$ and $K_q$ for every $q\geq 5$
				are $\Z$-connected.
				
				\item\emph{(\cite{ChenEschenLai2008})} The graph $K_{4,4}$ is $\Z$-connected. 
				
				\item\emph{(\cite{DeVosXuYu2006})}
				%For $n\ge 3$, The even wheel $W_{2k}=K_1\vee C_{2k}$ 
				%The cycle $C_n$ is called the rim, and the new vertex is called the center. A wheel is even if its rim has even length. For every integer $k\ge 2$, the even wheel $W_{2k}$ is $\Z$-connected.
				The even wheel $W_{2k}=K_1\vee C_{2k}$ for every $k\ge 2$ is $\Z$-connected. 
			\end{enumerate}
		\end{theorem}

		In this paper, we will often choose a $\Z$-connected induced subgraph whose vertex set
		is maximal under inclusion. By \Cref{fnd:operations}(2),
		every vertex outside that set has at most one neighbor in it.
		We will use this fact to determine the possible edges between
		the subgraph and the remaining vertices.
	%	The complete graphs of order at least $5$, which are	$\Z$-connected by \Cref{fnd:special graphs}(2), 
		The special $\Z$-connected graphs in \Cref{fnd:special graphs} will often be
		the first subgraphs that we choose.
		
		%Below, a vertex set $U$ is called $\mathbb Z_3$-connected when $G[U]$ is $\mathbb Z_3$-connected. Such a maximal set exists by finiteness and (1) of \Cref{fnd:operations}. A nontrivial $\mathbb Z_3$-connected graph is connected, since the sum of a boundary over a component is zero. It has minimum degree at least two, since degree one precludes zero boundary.
		
		\subsection{Joins and related graph classes}\label{sec:join_bipa}
		
		We begin with a characterization of the joins that admit a nowhere-zero $3$-flow. We then apply it to complete multipartite graphs.
		
		%删掉
		\begin{theorem}[Luko\v{t}ka and Rollov\'a, {\cite{LR}}]
			\label{thm:join-3-flow}
			Let \(G\) and \(H\) be nonempty loopless graphs. If one factor is \(K_1\) and the other has an isolated vertex, then \(G\vee H\) admits no nowhere-zero flow. In all other cases, \(G\vee H\) admits a nowhere-zero \(3\)-flow unless, up to symmetry, one of the following conditions holds. In each exceptional case, \(G\vee H\) has flow number \(4\).
			\begin{enumerate}
				\item $G=K_1$, $H$ has no isolated vertices, and some component of $H$
				is an odd-circuit-tree, meaning that every block of that component
				is an odd cycle.
				\item $G=K_1\cup K_2$ and $H=nK_1$ for some $n\ge2$.
				\item $G=K_2$ and $H=nK_2$ for some $n\ge1$.
				\item $G=2K_1$ and $H=K_1\cup nK_2$ for some $n\ge1$.
			\end{enumerate}
		\end{theorem}
		
		For later use, let
		\begin{equation}\label{eq:join-exceptions}
			\begin{aligned}
				\mathcal F={}&\{(K_2\cup K_1)\vee mK_1\colon m\ge2\}
				\cup\{K_2\vee nK_2\colon n\ge1\}\cup\{2K_1\vee(K_1\cup pK_2)\colon p\ge1\}.
			\end{aligned}
		\end{equation}
		By \Cref{thm:join-3-flow}, a join whose factors each have at least two
		vertices admits a nowhere-zero $3$-flow if and only if it is not
		isomorphic to any  graph in $\mathcal F$.
		
		We first record the consequences for a bipartite factor joined to an isolated vertex.
		
		\begin{corollary}\label{fnd:bipartite-cone}
			If $F$ is a bipartite graph without isolated vertices, then $K_1\vee F$
			admits a nowhere-zero $3$-flow.
		\end{corollary}
		
		\begin{proof}
			If $V(F)=\varnothing$, then $K_1\vee F=K_1$, and the empty assignment
			is a nowhere-zero $3$-flow.
			Otherwise, since $F$ is a bipartite graph without isolated vertices, every component of $F$ contains at least
			an edge. Since $F$ has no odd cycles, none of its components is an
			odd-circuit-tree. The result follows from \Cref{thm:join-3-flow} (1).
		\end{proof}
		
		We also recall the following result on complete bipartite graphs,
		which is recorded in \cite{LR}.
		
		\begin{theorem}[Shahmohamad, \cite{Shahmohamad2002}]
			\label{lem:complete-bipartite-3-flow}
			Every complete bipartite graph $K_{m,n}$ with $m,n\ge2$ admits a
			nowhere-zero $3$-flow.
		\end{theorem}
		
		For later reference, we collect this result and the case of two
		vertices joined by parallel edges in the following corollary.
		
		\begin{corollary}\label{fnd:bipartite}
			Each of the following holds. 
			\begin{enumerate}[label=\textup{(\arabic*)}]
				\item A graph consisting of two vertices joined by $m\ge2$ parallel edges
				has a nowhere-zero $3$-flow. 
				\item 
				Every complete bipartite graph $K_{p,q}$
				with $p,q\ge2$ also has a nowhere-zero $3$-flow.
				\item $K_{3,q}$ is not $\F$-connected for any $q\ge3$.
			\end{enumerate}
		\end{corollary}
		
		\begin{proof}
			By \Cref{fnd:operations}, two parallel edges form a $\Z$-connected
			graph, and adding the remaining edges preserves $\Z$-connectivity.
			Hence the resulting graph has a nowhere-zero $3$-flow. 
			The existence of a nowhere-zero $3$-flow on $K_{p,q}$ follows from
			\Cref{lem:complete-bipartite-3-flow}.
			
			For the last assertion, 
         we recall the argument of Chen, Eschen and Lai
\cite{ChenEschenLai2008}, 
let $a,b,c$ form the part of size three in
			$K_{3,q}$ and direct all edges towards this part. If the boundary is
			zero at a vertex of the other part, its three incident edges must have
			the same nonzero value in $\F$. Thus zero boundary on that part forces
			equal boundaries at $a,b,c$. In particular, the zero-sum boundary
			$(1,-1,0)$ at $a,b,c$ and zero elsewhere cannot be realized. 
		\end{proof}
		
		We next apply \Cref{thm:join-3-flow} to complete multipartite graphs.
		When the graph has order at least four, $2$-connectivity excludes a part containing all but one vertex and allows a join decomposition with both factors of order at least two.
		
		\begin{lemma}\label{fnd:multipartite}
			Every $2$-connected complete multipartite simple graph other than $K_4$ admits a nowhere-zero $3$-flow. In particular, every $2$-connected
			$(K_2\cup K_1)$-free graph other than $K_4$ has a nowhere-zero $3$-flow.
		\end{lemma}
		
		\begin{proof}
			Let $G$ be a $2$-connected complete multipartite simple graph, and let
			$n=|V(G)|$. If $n=3$, then $G=K_3$, which has a nowhere-zero $3$-flow.
			Suppose that $n\ge4$. Every part has at most $n-2$ vertices, since
			each vertex has degree at least $2$. We can therefore divide the
			parts into two groups, each containing at least two vertices in
			total. If some part has at least two vertices, choose that part as
			one group and all remaining parts as the other. If every part is a
			singleton, choose two parts as one group and the remaining parts as
			the other. The subgraphs induced by the two groups give a join
			decomposition of $G$ with both factors of order at least two.
			
			By \Cref{thm:join-3-flow}, it suffices to show that $K_4$ is the only
			complete multipartite graph in $\mathcal F$.
			For any edge \(xy\in E(G)\) and any vertex \(z\in V(G)\setminus\{x,y\}\), the vertices \(x\) and \(y\) lie in different parts, so at least one of \(xz\) and \(yz\) belongs to \(E(G)\). Thus, every complete multipartite
			graph is $(K_2\cup K_1)$-free.
			In  all graphs of  type $(K_2\cup K_1)\vee mK_1$, the first factor induces
			$K_2\cup K_1$. In all graphs of  type $K_2\vee nK_2$ with $n\ge2$, one edge
			of the matching and one endvertex of another induce $K_2\cup K_1$.
			In all graphs of  type $2K_1\vee(K_1\cup pK_2)$, the second factor contains
			an induced $K_2\cup K_1$. The only remaining graph is
			$K_2\vee K_2=K_4$, which has a flow number of $4$ by
			\Cref{thm:join-3-flow}. This proves the first conclusion.
			
			For the second conclusion, let $H$ be a 2-connected  $K_1\cup K_2$-free graph. We have that $H$ is $(K_2\cup K_1)$-free if and only
			if its complement $\overline{H}$ is $P_3$-free.
			Since every component of a $P_3$-free graph
			is complete,
			$\overline{H}$ is a disjoint union of complete graphs,
			so
			$H$ is complete multipartite.
			The first conclusion now gives a nowhere-zero $3$-flow on $H$ whenever $H\ne K_4$.
		\end{proof}
		
		The same shortest path argument shows that every connected $P_3$-free
		graph is complete. This observation and \Cref{fnd:multipartite}
		give the following corollary.
		
		\begin{corollary}\label{cor:basic_1}
			Every connected graph of minimum degree at least two that is
			$P_3$-free or $(K_1\cup K_2)$-free, other than $K_4$, admits
			a nowhere-zero $3$-flow.
		\end{corollary}
		
		\begin{proof}
			Since every connected $P_3$-free graph is complete and every
			$(K_1\cup K_2)$-free graph is complete multipartite by the proof
			of \Cref{fnd:multipartite}, $G$ is complete multipartite in either
			case. Since $\delta(G)\ge2$, every part has at most $|V(G)|-2$
			vertices. After deleting any one vertex there are still vertices
			in at least two parts, so the remaining graph is connected.
			Hence $G$ is $2$-connected and \Cref{fnd:multipartite} applies.
		\end{proof}
		
		%The same conclusions apply to a complete multipartite graph $G$ with minimum degree at least two. Indeed, every part has at most $|V(G)|-2$ vertices. After deleting any one vertex there are still vertices in at least two parts, so the remaining graph is connected. Hence $G$ is $2$-connected and \Cref{fnd:multipartite} applies.
		
		Complete multipartite graphs also arise when the forbidden graph is $Z_1$. The following characterization is due to Olariu.
		
		\begin{theorem}[Olariu, \cite{Olariu}]
			\label{thm:olariu-z1-free}
			A graph is $Z_1$-free if and only if each of its components is $K_3$-free or complete multipartite.
		\end{theorem}

        Combining \Cref{thm:olariu-z1-free} with \Cref{cor:basic_1} gives the
following reduction. 
     %   The same shortest path argument shows that every connected $P_3$-free 
	%	graph is complete. This observation and \Cref{fnd:multipartite}
	%	give the following corollary.
		
		%\begin{corollary}\label{cor:basic}
		%Every connected graph of order at least five and minimum degree at least two that is $P_3$-free or $(K_2\cup K_1)$-free admits a nowhere-zero $3$-flow.
		
		%Let $T$ be a graph. The following statements are equivalent.
		%\begin{enumerate}[label=\textup{(\roman*)}]
		%\item There exists an integer $n_0$ such that every $3$-edge-connected  $\{Z_1,T\}$-free graph of order at least $n_0$ admits a nowhere-zero $3$-flow.
		%\item There exists an integer $n_1$ such that every $3$-edge-connected     $\{K_3,T\}$-free graph of order at least $n_1$ admits a   nowhere-zero $3$-flow.
		%\end{enumerate}
		%\end{corollary}

		\begin{corollary}\label{cor:basic_2}
			Let $T$ be a graph. The following statements are equivalent.
			\begin{enumerate}[label=\textup{(\roman*)}]
				\item There exists an integer $n_0$ such that every $3$-edge-connected
				$\{Z_1,T\}$-free graph of order at least $n_0$ admits a
				nowhere-zero $3$-flow.
				\item There exists an integer $n_1$ such that every $3$-edge-connected
				$\{K_3,T\}$-free graph of order at least $n_1$ admits a
				nowhere-zero $3$-flow.
			\end{enumerate}
		\end{corollary}

		\begin{proof}
			Since $Z_1$ contains a triangle, every $\{K_3,T\}$-free graph is
			$\{Z_1,T\}$-free. Thus (i) implies (ii) with $n_1=n_0$.
			
			Conversely, 
            suppose that there is an integer $n_1$ such that every
			$3$-edge-connected $\{K_3,T\}$-free graph of order at least $n_1$
			admits a nowhere-zero $3$-flow.  
            Let
			$G$ be a $3$-edge-connected $\{Z_1,T\}$-free graph of order at least
			$\max\{n_1,5\}$. If $G$ is $K_3$-free, then it is $\{K_3,T\}$-free and the choice of $n_1$ 
			gives the required flow. Otherwise, since $G$ is connected and contains a triangle,
			\Cref{thm:olariu-z1-free} shows that $G$ is complete multipartite
			and hence $(K_2\cup K_1)$-free. Since $\delta(G)\ge3$ and
			$|V(G)|\ge5$, \Cref{cor:basic_1} gives a nowhere-zero $3$-flow on $G$.
			Thus (i) holds with $n_0=\max\{n_1,5\}$.
		\end{proof}

		%\begin{corollary}\label{cor:basic}
		%Every connected graph of order at least five and minimum degree at least two that is $P_3$-free or $(K_2\cup K_1)$-free admits a nowhere-zero $3$-flow. For any $T$, the pair $\{Z_1,T\}$ is sufficient if and only if $\{K_3,T\}$ is sufficient.
		%\end{corollary}

		%For $T=S_{1,1,3}$, we shall use the following result on induced odd cycles.
		
		%\begin{lemma}[Dabrowski, Lozin, Raman, and Ries, {\cite{DLRR}}]\label{fnd:dlrr-odd-cycle}
		%Let $G$ be a connected $\{K_3,S_{1,1,3}\}$-free graph. If $G$ contains an induced odd cycle $C$ of length at least seven, then $G=C$.
		%\end{lemma}
		
		\subsection{Ramsey bounds and large cliques}\label{sec:ramsey-cliques}
		
		We next introduce the Ramsey bound used below to obtain a large clique.
		
		\begin{theorem}[Erd\H{o}s and Szekeres, \cite{ErdosSzekeres1935}]
			\label{fnd:ramsey}
			Let $R(a,b)$ be the least integer such that every graph with at least
			$R(a,b)$ vertices contains an independent set of size $a$ or a complete
			subgraph of order $b$. For all positive integers $a$ and $b$,
			\[
			R(a,b)\le\binom{a+b-2}{a-1}.
			\]
		\end{theorem}

		\section{Forbidden subgraphs that guarantee a nowhere-zero 3-flow}
		\label{sec:sufficient}
		The necessity part of the theorems is proved in \Cref{sec:obstructions}. Now we consider the sufficiency part of it, which has been proved %in \Cref{sec:fnd,sec:sufficient} 
		by dividing several results. 
		
		\subsection{\texorpdfstring{Proof of sufficiency in  \Cref{thm:single}}{Proof of  the single-graph theorem}}\label{suf:section-1}
		
		%We first prove \Cref{thm:single}.
		
		%	\medskip\noindent\textbf{The sufficiency part.}
		If $H=P_3$ or $H=K_2\cup K_1$, then \Cref{cor:basic_1} gives a nowhere-zero
		$3$-flow for every $3$-edge-connected $H$-free graph of order at least
		five. Since $|V(H)|\ge3$, these are the only graphs in the statement that
		are induced in $P_3$ or $K_2\cup K_1$. Thus $n_0=5$ suffices.\qed

		\Needspace{5\baselineskip}
		\subsection{\texorpdfstring{Proof of sufficiency in \Cref{thm:main}}{}}\label{suf:section-2}

		We prove the sufficient conditions in the order given in \Cref{thm:main}. 
		First, consider $\{K_{1,3},2K_3\}$-free graphs with minimum degree at least three. We show that a sufficiently large graph in this class contains a $K_6$. 
		We then choose a maximal $\mathbb Z_3$-connected induced subgraph containing  clique $K_6$ and determine the components outside it.

		\begin{theorem}\label{thm:claw-triangles}
			Let $G$ be a $\{\claw,2K_3\}$-free graph of minimum degree at least
			three. If $|V(G)|>3(1+(R(3,5)-1)^2)$, then $G$ is $\mathbb Z_3$-connected.
		\end{theorem}
		
		\begin{proof}
			Suppose that $G$ is a $\{\claw,2K_3\}$-free graph with $\delta(G)\ge 3$ and $|V(G)|>3(1+(R(3,5)-1)^2)$. 
			For any vertex $v$ of $G$, since $d_G(v)\ge 3$, we may choose three 
			distinct neighbors $x,y,z$ of $v$. If $x,y,z$ were pairwise nonadjacent,
			then $G[\{v;x,y,z\}]\cong K_{1,3}$, contrary to the assumption that $G$ is claw-free. 
			Thus, at least two of \(x, y, z\) are adjacent. Without loss of generality, assume that \(xy \in E(G)\). Then \(v, x, y\) induce a triangle containing \(v\). Therefore,  every vertex of $G$ belongs to a triangle. 
			Fix a triangle $C_0$. A triangle $C_0'$ through any vertex $v$
			either meets $C_0$ or has an edge to $C_0$, since otherwise the two
			triangles $C_0\cup C_0'$ would induce a $2K_3$, a contradiction. Thus every vertex is within distance two of $C_0$. 
			
			We claim that  $G$ contains a $K_6$. 
			Suppose, to the contrary, that $G$ is $K_6$-free. 
			For each vertex $v$, $N_G(v)$ 
			contains neither three pairwise nonadjacent vertices nor a clique of
			order five. 
			%, since such a clique together with $v$ would form a $K_6$.
			By the definition of $R(3,5)$ in \Cref{fnd:ramsey}, %every vertex has degree at most $d=R(3,5)-1$. 
			$\Delta(G)\le d=R(3,5)-1$. 
			There are at most $1+d+d(d-1)=1+d^2$
			vertices at distance at most two from a given vertex.  Applying this 
			bound to the three vertices of $C_0$ gives $|V(G)|\le 3(1+d^2)$, 
			a contradiction. 
			
			Let $Q$ be the vertex set of a $K_6$ in $G$. 
			By \Cref{fnd:special graphs}(2),
			$G[Q]$ is $\Z$-connected. Choose $U\supseteq Q$ maximal under
			inclusion such that $G[U]$ is $\Z$-connected. 
			If $U=V(G)$, then $G=G[U]$ is $\Z$-connected. 
			Otherwise, let $L=V(G)\setminus U$ and suppose that $L$ is nonempty. 
			By the maximality of $U$, each vertex of $L$ has at most one neighbor in $U$ by \Cref{fnd:operations} (2). If $G[L]$ contained a triangle $T$, then 
			at most three vertices of $Q$ would have a neighbor in $V(T)$, which implie that three of
			the remaining vertices of $Q$ induce a $K_3$, and together with $T$, we get an induced $2K_3$, a contradiction.
			Hence $G[L]$ is $\{K_{1,3},K_3\}$-free. 
			%It follows that each vertex of $L$ has at most two neighbors in $L$. Since $\delta(G)\ge3$, each has exactly two neighbors in $L$ and one in $U$. 
			It follows that $d_L(l)\le 2$ for each vertex $l\in L$. 
			Since $\delta(G)\ge3$, $d_L(l)=2$ and $d_U(l)=1$. Thus each
			component of $G[L]$ is a cycle of length at least four.
			
			For $h\in U$, let $A_h=N_L(h)$.  We claim that $G[A_h]$ is a clique of order at most two if $A_h\ne \varnothing$.  
            Otherwise, since $G[L]$ is $K_3$-free, there exist two nonadjacent vertices $x_1,x_2$ of $A_h$. 
			Since $G[U]$ is connected and contains $Q$, $h$ has a neighbor $h'$ in $U$. Each vertex of $A_h$ has $h$ as its only neighbor in $U$. Then $G[\{h;x_1,x_2,h'\}]\cong K_{1,3}$, a contradiction. 
			%Thus two nonadjacent vertices of $A_h$, together with $h'$, would be three independent neighbors of $h$.
			It follows that $A_h$ is a clique of size at most two. 
			If $x\in A_h$, then any two neighbors $x_1,x_2$ of $x$ on its cycle are nonadjacent. At least one of $x_1,x_2$
			is adjacent to $h$, since otherwise $G[\{x;x_1,x_2,h\}]\cong \claw$, a contradiction. 
			%they and $h$ would be the leaves of a claw centered at $x$. 
			Hence each nonempty $A_h$ consists of two
			consecutive vertices on one cycle. Each vertex of $L$ has just one
			neighbor in $U$, so these pairs partition the vertex set of each
			cycle. In particular, each cycle has even length.

			Let $D$ be a component of $G[L]$, and let $H=G[U\cup V(D)]$.
			Each vertex of $D$ has exactly one neighbor in $U$. Thus $H/G[U]$
			is an even wheel with rim $D$ and the contracted vertex as its center.
			By \Cref{fnd:special graphs}(4), this wheel is $\F$-connected. 
			Since $G[U]$ is also $\F$-connected, \Cref{fnd:operations}(3) shows
			that $H$ is $\F$-connected. This contradicts the maximality of $U$,
			since $U\subsetneq V(H)$. Hence $U=V(G)$, and the result follows.
		\end{proof}

		For \Cref{case:$Z_1$}, we may assume that $G$ is $K_3$-free. Indeed, by \Cref{thm:olariu-z1-free}, a connected $Z_1$-free graph containing a triangle is complete multipartite, and \Cref{cor:basic_2} and its proof give the required flow. %whenever $|V(G)|\ge5$. 
		In a $K_3$-free graph each neighborhood is independent. We first consider the forbidden graphs obtained by adding isolated vertices to $P_3$ or to $K_{1,3}$.
		
		\begin{theorem}\label{thm:path-isolates}
			Let $G$ be a $K_3$-free graph of minimum degree at least three.
			Suppose that one of the following holds.
			\begin{enumerate}[label=\textup{(\roman*)}]
				\item $G$ is $(P_3\cup sK_1)$-free for some integer $s\ge1$ and
				$|V(G)|\ge R(4s,3)$.
				\item $G$ is $(\claw\cup 2K_1)$-free and $|V(G)|\ge29$.
			\end{enumerate}
			Then $G$ admits a nowhere-zero $3$-flow. Moreover, $G$ is $\F$-connected if and only if $G$ is not isomorphic to $K_{3,|V(G)|-3}$.
		\end{theorem}
		
		\begin{proof}
			Let $G$ be a $\{K_3,P_3\cup sK_1\}$-free or $\{K_3,\claw\cup 2K_1\}$-free graph  with $\delta(G)\ge 3$ for $s\ge1$.
			%and  $|V(G)|\ge1+\sum_{i=0}^{2s+3}(5s+14)^i$.
			%Let $G$ be a $\{K_3,\claw\cup 2K_1\}$-free graph with $\delta(G)\ge 3$ and $|V(G)|\ge 39$.  
			Or equivalently, $G$ is $\{K_3,K_{1,k}\cup sK_1\}$-free, where $k=2$ in (i), and $k=3$ and $s=2$ in (ii). We first choose an independent set $I$ in $G$.

			In (i), since $G$ is $K_3$-free and $|V(G)|\ge R(4s,3)$, there is
			an independent set $I$ of size $4s$.
			
			In (ii), for any vertex $q$ of $G$, since $\delta(G)\ge3$ and $G$ is
			$K_3$-free, $q$ and any three of its neighbors induce a $\claw$, denoted by $Q$.
			The vertices outside $Q$ with no neighbor in $Q$ induce a clique,
			since two nonadjacent such vertices together with $Q$ would induce a $\claw\cup 2K_1$.
			This clique has at most two vertices since $G$ is $K_3$-free.
			Thus
			\(|V(G)|\le 4+\sum_{u\in V(Q)}(d_G(u)-d_Q(u))+2
			\le 4+4\Delta(G)-6+2=4\Delta(G).
			\)
			Since $|V(G)|\ge29$, there is a vertex $v$ of degree at least eight.
			Let $I=N(v)$. Thus in both cases $|I|\ge4s$. 
			
			Let $U$ be the set of vertices with at least $k$ neighbors in $I$.
			Since $I$ is independent, we have $I\subseteq V(G)\setminus U$.
			Fix $u\in U$ and choose $k$ distinct neighbors $u_1,u_2,\cdots, u_k$ of $u$ in $I$.
			If $u$ had at least $s$ nonneighbors in $I$, then any $s$ of them,
			together with $u$ and the $k$ chosen neighbors $u_1,u_2,\cdots, u_k$, would induce a
			$K_{1,k}\cup sK_1$, a contradiction.
			Thus every vertex in $U$ has at most $s-1$ nonneighbors in $I$.
			It follows that any two distinct vertices  $u_3,u_4\in U$ have at least
			$|I|-2(s-1)>0$ common neighbors in $I$. Since $G$ is $K_3$-free, $u_3u_4\notin E(G)$. 
			%these two vertices cannot be adjacent. 
			Hence $U$ is independent.
			
			\par \emph{Claim. $\Delta(G-U)\le1$.}
			\par \emph{Proof of the Claim.} 
			We claim that $\Delta(G-U)\le1$. Suppose, to the contrary, that
			$y$ has two distinct neighbors $p,q$ in $G-U$, where $y\notin U$.
			Since $G$ is $K_3$-free, $pq\notin E(G)$. 
			
			In (i), for each $z\in\{p,y,q\}$, we have
			$|(\{z\}\cup N(z))\cap I|\le1$ since $I$ is independent and $z\notin U$.
			Thus at least $|I|-3\ge s$ vertices of $I$ lie outside the path $pyq$
			and have no neighbor on it. Any $s$ of them, together with $p,y,q$,
			induce a $P_3\cup sK_1$, a contradiction.
			
			In (ii), put $L=V(G)\setminus(I\cup U)$. Then $v\in U$ since $I=N(v)$.
			Each vertex of $G-U$ has at most two neighbors in $I$. In particular,
			at most four vertices of $I$ belong to $\{p,q\}$ or are adjacent to
			$p$ or $q$. If $y$ has a neighbor $u\in U$, %then neither $p$ nor $q$ is adjacent to $u$. 
			then $\{up,uq\}\cap E(G)=\varnothing$. 
			Thus at least $|I|-1-4\ge3$ neighbors of $u$
			in $I$ lie outside $\{p,q\}$ and are adjacent to neither $p$ nor $q$. 
            Any three such neighbors, together with $u, p, q,$  induce a $\claw\cup 2K_1$, a contradiction. 
%Then $G[\{u\}\cup I]$ contains a $\claw$, 
			%Any three of them, together with $u,p,q$, induce a $\claw\cup 2K_1$,
	%		together with $p,q$, we get an induced  $\claw\cup 2K_1$,a contradiction. 
    Thus $y$ has no neighbor in $U$,
			and hence $y\in L$. 
			
			We claim that $L$ is a clique. Otherwise, suppose that there exist two vertices $l_1,l_2$ of $L$ are nonadjacent, then at least $|I|-4\ge3$
			vertices of $I$ would be adjacent to neither of them, and $G[\{v\}\cup I]$ contains a $\claw$,  together with $l_1,l_2$, we get an induced $\claw\cup 2K_1$, a contradiction. 
			%Any two nonadjacent vertices of $L$, together with $v$ and three of their common nonneighbors in $I$, would induce a $\claw\cup 2K_1$.
			Hence $L$ is a clique and $|L|\le2$ since $G$ is $K_3$-free. 
			As $\delta(G)\ge3$, $y$ has exactly two neighbors $y_1,y_2$ in $I$ and one
			neighbor $z$ in $L$. Then $G[\{y;y_1,y_2,z\}]\cong K_{1,3}$. 
			%These three neighbors and $y$ induce a $\claw$.
			At least $|I|-4\ge2$ vertices of $I$ are adjacent to neither $y$ nor
			$z$. Any two of them, together with this claw, induce a
			$\claw\cup 2K_1$, a contradiction. This proves the claim.\qed 
			
			Since $\delta(G)\ge3$, every vertex of $V(G)\setminus U$ has at least
			two neighbors in $U$.
			
			\Needspace{6\baselineskip}
			Suppose first that $|U|\ge4$. Choose a set $A\subseteq U$ of size four. Since $G$ is $K_{1,k}\cup sK_1$-free, each vertex of $A$ has at most $s-1$ nonneighbors in $I$, and thus at least $|I|-4(s-1)\ge4$ vertices of $I$ are adjacent to every vertex of $A$. Let $B$ be a set of four such vertices. Then $G[A\cup B]\cong K_{4,4}$ and is $\F$-connected by \Cref{fnd:special graphs}(3).
			
			Choose two distinct vertices $a,b\in A$ and put $J=N_I(a)\cap N_I(b)$.
			Then $B\subseteq J$ and $|J|\ge |I|-2(s-1)$. By \Cref{fnd:operations}(2),
			we may add the vertices of $J\setminus B$ one at a time. Every vertex of
			$U\setminus A$ has at least
			\(|J|-(s-1)\ge |I|-3(s-1)\ge s+3
			\)
			neighbors in $J$. By \Cref{fnd:operations}(2), we may add these
			vertices one at a time to obtain the $\F$-connected graph $G[U\cup J]$.
			Every vertex of $V(G)\setminus(U\cup J)$ has at least two neighbors
			in $U$, so we can add the remaining vertices in the same way.
			Thus $G$ is $\F$-connected.
			
			Suppose now that $|U|\le3$. If two vertices $v_1,v_2$ of
			$V(G)\setminus U$ are adjacent, then $N_U(v_1)\cap N_U(v_2)=\varnothing$
			since $G$ is $K_3$-free. As $|N_U(v_1)|,|N_U(v_2)|\ge2$, we would have
			$|U|\ge|N_U(v_1)|+|N_U(v_2)|\ge4$, a contradiction.
			Hence $V(G)\setminus U$ is independent.
			This set is nonempty because it contains $I$, and since $\delta(G)\ge3$,
			each of its vertices has at least three neighbors in $U$.
			Therefore $|U|=3$, and every vertex of $V(G)\setminus U$ is adjacent
			to all three vertices of $U$. It follows that $G$ is the complete
			bipartite graph $K_{3,|V(G)|-3}$.
			By \Cref{fnd:bipartite}, $G$ admits a nowhere-zero $3$-flow and
			is not $\F$-connected. This proves both assertions.
		\end{proof}
		
		Notice that in \Cref{thm:path-isolates} the order conditions in (i)
		and (ii) can be replaced by $\alpha(G)\ge4s$ and $\Delta(G)\ge8$,
		respectively.
		% End manuscript text.

		It remains to consider $\fork$ in \Cref{case:$Z_1$}.
		We first make
		the following observation of
		$\{K_3,\fork\}$-free graphs.
		
		\begin{lemma}\label{lem:fork-path}
			Let $G$ be a $K_3$-free graph. Then $G$ is $\fork$-free
			if and only if for every induced path $pqrs$ in $G$,
			\(|N(p)\setminus(N(r)\cup N(s))|\le1.
			\)
		\end{lemma}
		
		\begin{proof}
			Suppose that $G$ is $\fork$-free. If there exist two distinct
			vertices $x,y\in N(p)\setminus(N(r)\cup N(s))$, then $x,y,q$
			are pairwise nonadjacent since $G$ is $K_3$-free.
			It follows that $G[\{p;x,y,q,r,s\}]\cong\fork$, a contradiction.
			
			Conversely, suppose that $G$ contains $\fork$ as an induced
			subgraph. Let $p$ be its vertex of degree three, $pqrs$ its
			path of length three starting at $p$, and $x,y$ the other two
			neighbors of $p$ in $\fork$. Then
			$x,y\in N(p)\setminus(N(r)\cup N(s))$, a contradiction.
		\end{proof}
		
		\begin{lemma}\label{lem:fork-diameter}
			Let $G$ be a connected $\{K_3,\fork\}$-free graph. 
            %If $\delta(G)\ge3$,	then the diameter of $G$ is at most five. 
            If $\delta(G)\ge2$ and $G$ contains $K_{4,4}$ as a subgraph, then $G$ is $\F$-connected.
		\end{lemma}
		\begin{proof}
			%Suppose first that $\delta(G)\ge3$ and the diameter of $G$ is at least six. Choose two vertices $v_0,v_6$ at distance six and let $v_0v_1\cdots v_6$ be a shortest path between them. Since $\delta(G)\ge3$, $v_3$ has a neighbor $x$ outside this path. As $v_2$ is adjacent to neither $v_5$ nor $v_6$, by \Cref{lem:fork-path} applied to $v_3v_4v_5v_6$, $x$ is adjacent to $v_5$ or $v_6$. either $xv_5\in E(G)$ or $xv_6\in E(G)$. Similarly, either $xv_0\in E(G)$ or $xv_1\in E(G)$. %x$ is adjacent to $v_0$ or $v_1$. Thus there is a path of length at most four from $v_0$ to $v_6$, a contradiction.
			
			Suppose that $\delta(G)\ge2$ and $G$ contains a $K_{4,4}$ with
			vertex set $Q$.
			By \Cref{fnd:special graphs}(3), $G[Q]$ is $\F$-connected. Put
			\(D=Q\cup\{v\in V(G)\setminus Q:|N_Q(v)|\ge2\}.
			\)
			Then $G[D]$ is $\F$-connected by \Cref{fnd:operations}(2).
			
			We claim that $V(G)\setminus D$ is independent. Suppose, to the
			contrary, that $xy\in E(G-D)$. 
			Suppose first that at least one of $x$ and $y$ has a neighbor in $Q$. 
			By symmetry, we may assume that $x$ has a neighbor $b\in Q$.
			Since $y$ has at most one neighbor in $Q$, 
            we may choose
			$a\in N_Q(b)$ such that $ay\notin E(G)$. Then $abxy$ is an induced
			path. At least two of the four neighbors of $a$ in $Q$ are adjacent
			to neither $x$ nor $y$, contrary to \Cref{lem:fork-path}. 
			Suppose now that $|N_Q(x)|=|N_Q(y)|=0$.
			Let $Z$ be the set of vertices outside $Q$ having no neighbor in $Q$. 
			Then $x,y\in Z$. Let $C$ be the component of $G[Z]$ containing
			the edge $xy$. Since $G$ is connected, some vertex $z$ of $C$ has
			a neighbor $u$ outside $Z$. Since $z\in Z$, we have $u\notin Q$, which implies that $u$ has a neighbor $b$ in $Q$. Choose a neighbor $w$ of $z$
			in $C$. Since $G$ is $K_3$-free, $uw\notin E(G)$. It follows that $buzw$ is
			an induced path, and none of the four neighbors of $b$ in $Q$ is
			adjacent to $z$ or $w$, again contrary to \Cref{lem:fork-path}.
			This proves the claim.
			
			Since $\delta(G)\ge2$ and $V(G)\setminus D$ is independent, every
			vertex outside $D$ has at least two neighbors in $D$. By
			\Cref{fnd:operations}(2), we may add these vertices one at a time.
			Hence $G$ is $\F$-connected.
		\end{proof}

		We next give two lemmas on extending a flow. For an orientation $D$ of a graph, write
    \[
        \partial_D(v)=d_D^+(v)-d_D^-(v)\pmod 3,
    \]
    and say that $v$ is balanced in $D$ if $\partial_D(v)=0$.
		
		\begin{lemma}\label{lem:twouniversal}
			Let $G$ be a simple bipartite graph with parts $U,W$ and $\delta(G)\ge3$.
			If two vertices $a_1,a_2\in U$ are each adjacent to every vertex of
			$W$, then $G$ admits a nowhere-zero $3$-flow.
		\end{lemma}

\begin{proof}
    By \Cref{fnd:lift-integer}, it suffices to show that $G$
    admits a modulo $3$-orientation. 
    Observe that whenever at least two edges incident with a
    vertex remain unoriented, we can orient them to achieve
    any prescribed imbalance at that vertex.

    Let $X=U\setminus\{a_1,a_2\}$ and $H=G-\{a_1,a_2\}$.
    Since $d_H(x)=d_G(x)\ge 3$ for every $x\in X$ and $X$
    is independent, we may choose an orientation $D$ of $H$
    in which every vertex of $X$ is balanced. We call such
    an orientation admissible. Let
    \(Z=\{w\in W:\partial_D(w)=0\}.\)        
    Note that
    \[
        \sum_{w\in W}\partial_D(w)
        =-\sum_{x\in X}\partial_D(x)=0
        \pmod{3}.
    \]
    We first show that if $|Z|\ne 1$, then $D$ can be extended
    to a modulo $3$-orientation of $G$. For each $w\in W\setminus Z$,
    orient both $a_1w$ and $a_2w$ away from $w$ if
    $\partial_D(w)=1$, and towards $w$ if $\partial_D(w)=-1$.
    Then every vertex of $W\setminus Z$ is balanced, and the
    total contribution of these edges to the imbalance at
    each of $a_1$ and $a_2$ is $-\sum_{w\in W\setminus Z}\partial_D(w)=0$.
    If $|Z|\ge 2$, orient the paths $a_1wa_2$, $w\in Z$,
    as directed paths in such a way that $a_1$ is balanced.
    Then $a_2$ and every vertex of $Z$ are also balanced.
    This gives the desired modulo $3$-orientation of $G$.

    Suppose, to the contrary, that every admissible orientation
    of $H$ has exactly one balanced vertex in $W$.
    Fix an admissible orientation $D$ and let $Z=\{w\}$.
    Since $\delta(G)\ge 3$, there exists a vertex
    $x\in N_H(w)$. Reversing all edges incident with $x$
    yields another admissible orientation $D'$ in which $w$
    is no longer balanced. Hence there exists a vertex
    $w'\in N_H(x)\setminus\{w\}$ that is balanced in $D'$.

    We claim that $d_H(x)=3$. Otherwise, $d_H(x)\ge 4$.
    Keep the orientation of $xw$ as in $D$ and that of $xw'$
    as in $D'$, leaving all edges not incident with $x$
    unchanged. Since at least two edges incident with $x$
    remain unoriented, we can orient them so that $x$ is
    balanced. This gives an admissible orientation in which
    both $w$ and $w'$ are balanced, a contradiction.

    Let $S=N_H(x)$, so that $|S|=3$. We claim that for every
    orientation $D_0$ of $H-x$ in which all vertices of
    $X\setminus\{x\}$ are balanced, we have
    \begin{equation}\label{eq:twouniversal}
        \sum_{u\in S}\partial_{D_0}(u)=0
        \pmod{3}.
    \end{equation}
    Indeed, since $d_H(x)=3$, we may extend $D_0$ to an
    admissible orientation of $H$ by making $x$ either a
    source or a sink. Both extensions have exactly one
    balanced vertex in $W$ and agree on the imbalances of
    all vertices in $W\setminus S$. Consequently,
    \[
        |\{u\in S:\partial_{D_0}(u)=1\}|
        =
        |\{u\in S:\partial_{D_0}(u)=-1\}|,
    \]
    which proves \eqref{eq:twouniversal}.

    Now let $y\in X\setminus\{x\}$ with
    $N_H(y)\cap S\ne\varnothing$. Such $y$ exists since some vertex in $S$ is not balanced in an arbitrary orientation $D_0$. Let $p$ and $q$ denote
    the numbers of edges directed from $y$ to $S$ and from
    $S$ to $y$ in $D_0$, respectively. Reversing all edges
    incident with $y$ preserves the balance at every vertex
    of $X\setminus\{x\}$. Applying \eqref{eq:twouniversal}
    before and after this reversal yields $2(p-q)\equiv 0\pmod 3$, and hence $p\equiv q\pmod 3$.

    It follows that $|N_H(y)\cap S|=3$. Indeed, if
    $1\le |N_H(y)\cap S|\le 2$, we may choose $D_0$ so
    that all edges between $y$ and $S$ are directed away
    from $y$. This is possible by making $y$ a source
    when $d_H(y)=3$, and by suitably orienting its remaining
    edges when $d_H(y)\ge 4$. But then $p-q=|N_H(y)\cap S|\not\equiv 0\pmod 3$, a contradiction. Thus $p+q=3$, which together with
    $p\equiv q\pmod 3$ implies that either $p=3$ or $q=3$.

    Therefore, in $D$, every vertex of $X$ adjacent to a
    vertex of $S$ is adjacent to all three vertices of $S$,
    with all three corresponding edges directed either
    towards or away from it. It follows that all vertices
    of $S$ have the same imbalance in $D$. Since $w\in S$
    is balanced, all three vertices of $S$ are balanced,
    contradicting $|Z|=1$.
\end{proof}

        \begin{lemma}\label{lem:threeterminals}
    Let $G$ be a simple graph of minimum degree at least three, and let $A=\{a_1,a_2,a_3\}$ be an independent set with at
    least two common neighbors. Suppose that each component $C$
    of $G-A$ is bipartite with parts $P,Q$, where
    $P\ne\varnothing$. Suppose further that $N_C(a_i)$ is
    $P$, $Q$ or $\varnothing$ for each $i$, and $N_C(a_i)=P$
    for at least two vertices of $A$. A singleton component is
    viewed as having one empty part. Then $G$ admits a
    nowhere-zero $3$-flow.
\end{lemma}

\begin{proof}
    By \Cref{fnd:lift-integer}, it suffices to show that $G$ admits a modulo $3$-orientation. 
    
    For each component $C$ of $G-A$, let $P_C,Q_C$ denote its two parts and put $G_C=G[V(C)\cup A]$. Since $A$ is independent, the edge sets of the graphs $G_C$ form a partition of $E(G)$.

    First consider a component $C$ for which both parts have a neighbor in $A$. By symmetry, we may assume that
    \[
        N_C(a_1)=N_C(a_2)=P_C
        \quad\text{and}\quad
        N_C(a_3)=Q_C.
    \]
    Since $C$ is connected and both parts are nonempty,  $C$ has no isolated vertex. By \Cref{fnd:bipartite-cone}, the graph $K_1\vee C$ admits a modulo $3$-orientation $D$, where $z$ denotes the vertex added to $C$.

    We construct an orientation $D_C$ of $G_C$ by keeping the orientation of all edges of $C$. For each $q\in Q_C$, orient $a_3q$ in the same direction as $zq$ relative to $q$. For each $p\in P_C$, orient both $a_1p$ and $a_2p$ in the direction opposite to that of $zp$ relative to $p$. 
    This operation changes the difference between the
    outdegree and the indegree of each vertex of $P_C$
    by exactly $3$ or $-3$, while leaving that of each
    vertex of $Q_C$ unchanged. Thus every vertex of $C$
    remains balanced. Moreover, by construction, $\partial_{D_C}(a_1)=\partial_{D_C}(a_2)$.
    Since every vertex of $C$ is balanced, we have
    \[
        \partial_{D_C}(a_1)+\partial_{D_C}(a_2)
        +\partial_{D_C}(a_3)=0,
    \]
    and hence
    \[
        \partial_{D_C}(a_1)
        =\partial_{D_C}(a_2)
        =\partial_{D_C}(a_3).
    \]
    Orient every such component together with its incident
    edges to $A$ in this way.

    Next consider a component $C$ for which precisely two vertices of $A$, say $a_i$ and $a_j$, have neighbors in $C$. Then $N_C(a_i)=N_C(a_j)=P_C$. Since $\delta(G)\ge3$, we have $Q_C\ne\varnothing$, and every vertex of $Q_C$ has at least three neighbors in $P_C$. In particular, $|P_C|\ge3$. Thus the graph $G[V(C)\cup\{a_i,a_j\}]$ is bipartite with parts $P_C$ and $Q_C\cup\{a_i,a_j\}$ and has minimum degree at least three. By \Cref{lem:twouniversal}, it admits a modulo $3$-orientation. Hence $G_C$ admits an orientation in which every vertex is balanced.

    Let $D_0$ be the union of the orientations obtained
    above. It follows that every vertex outside $A$ in
    $D_0$ is balanced and
    \[
        \partial_{D_0}(a_1)
        =\partial_{D_0}(a_2)
        =\partial_{D_0}(a_3)=t
    \]
    for some $t\in\mathbb Z_3$, where $t=0$ if no
    component has been oriented.

    Let $F$ be the subgraph of $G$ induced by $A$ and
    all the remaining components of $G-A$. For each
    such component $C$, we have
    
\[
        N_C(a_1)=N_C(a_2)=N_C(a_3)=P_C.
    \]
    Consequently, $F$ is bipartite with one part
    $W=\bigcup_C P_C$ and the other part containing $A$.
    Moreover, every vertex of $A$ is adjacent to every
    vertex of $W$. Thus $W$ is precisely the set of
    common neighbors of the vertices of $A$, and so
    $|W|\ge2$. Note also that $d_F(v)=d_G(v)\ge3$ for every $v\in V(F)\setminus A$.
    It remains to find an orientation $D_F$ of $F$ such
    that every vertex of $V(F)\setminus A$ is balanced and
    \[
        \partial_{D_F}(a_1)
        =\partial_{D_F}(a_2)
        =\partial_{D_F}(a_3)=-t.
    \]

    Suppose first that $t=0$. If $|W|=2$, then
    $F=K_{3,2}$, since otherwise a vertex of
    $V(F)\setminus(A\cup W)$ would have degree at most two.
    Writing $W=\{w_1,w_2\}$, we obtain a modulo
    $3$-orientation of $F$ by directing each of the three
    paths $w_1a_iw_2$ from $w_1$ to $w_2$.
    If $|W|\ge3$, then $\delta(F)\ge3$, and the desired
    orientation follows from \Cref{lem:twouniversal}.

    Suppose now that $t\ne0$. Let $F'$ be obtained from
    $F$ by adding a new vertex $z$ to the part $W$ and
    joining $z$ to each vertex of $A$. Since $|W|+1\ge3$,
    we have $\delta(F')\ge3$. By \Cref{lem:twouniversal},
    $F'$ admits a modulo $3$-orientation $D'$.

    Since $d_{F'}(z)=3$, the vertex $z$ is either a source
    or a sink in $D'$. Reversing all edges of $D'$ if
    necessary, we may assume that $z$ is a sink if $t=1$
    and a source if $t=-1$. Deleting $z$ from $D'$ yields
    an orientation $D_F$ of $F$ in which every vertex
    outside $A$ is balanced and $\partial_{D_F}(a_i)=-t$ for each $i\in\{1,2,3\}$.
    In either case, combining $D_0$ and $D_F$ gives a
    modulo $3$-orientation of $G$, as desired.
\end{proof}

		The number of common neighbors in \Cref{lem:threeterminals} cannot be reduced to one. Let $A=\{a_1,a_2,a_3\}$ be independent and let $G-A$ consist of two disjoint claws and an isolated vertex $w$. Join $w$ to all vertices of $A$. For $i=1,2$, join each leaf of the $i$th claw to $a_i$ and $a_{i+1}$.
		Then $w$ is the only common neighbor of the vertices of $A$. In a modulo $3$-orientation, the three leaves of the first claw
		are either all sources or all sinks.
		Their total contribution at $a_1$ is zero modulo three, whereas
		the only remaining edge at $a_1$ is $a_1w$, a contradiction.

	%	\Needspace{7\baselineskip}
		We now prove the following result.
		
		\begin{theorem}\label{thm:fork}
			Every connected $\{K_3,\fork\}$-free graph of minimum degree at least
			three and of order at least $343$ admits a nowhere-zero $3$-flow.
			Furthermore, this also holds for $\{Z_1,\fork\}$-free graphs.
		\end{theorem}
		
		\begin{proof}
			Suppose first that $G$ is a $\{K_3,\fork\}$-free graph with $\delta(G)\ge 3$ and $|V(G)|\ge 343$. 
			By \Cref{lem:fork-diameter}, 
			we may assume that
			$G$ contains no $K_{4,4}$ as a subgraph. 
			%, since otherwise $G$ is $\F$-connected by \Cref{lem:fork-diameter} and hence admits a nowhere-zero $3$-flow.
			Choose a vertex $v$ of degree $d=\Delta(G)$. For each $i\ge0$, let
			$L_i$ be the set of vertices at distance $i$ from $v$. Since $G$ is $K_3$-free, $L_1=N(v)$ is independent. Thus for each
			$w\in L_1$, all neighbors of $w$ other than $v$ lie in $L_2$.
			Since $\delta(G)\ge3$, we have $2\le |N_{L_2}(w)|=d_G(w)-1\le d-1$. 
			In particular, $|L_2|\ge2$. Let us first prove two related claims. 
            Put
			\(B=\{x\in L_2:N_{L_3}(x)\ne\varnothing\}.  
			\) 

            \vspace{3mm}
			\par \emph{Claim 1. $|V(G)|\le1+d^2$.}
			\par \emph{Proof of the Claim 1.} 
			%We first show that $|V(G)|\le1+d^2$. %Each vertex of $L_1$ has at most $d-1$ neighbors in $L_2$. 
			If $L_3=\varnothing$, then
			$|V(G)|=1+d+|L_2|\le1+d+e(L_1,L_2)\le1+d^2$. 
			Suppose now that $L_3\ne\varnothing$.

			%Every vertex of $L_3$ has a neighbor in $B$, so %$B\ne\varnothing$ since  
            If $L_3\ne \varnothing$, then $B\ne\varnothing$. 
			For  $x\in B$, choose $w\in N_{L_1}(x)$ and $z\in N_{L_3}(x)$. 
			Then $vwxz$ is an induced path. Since $z$ has no neighbor in 
			$L_1=N(v)$, by \Cref{lem:fork-path} we have $|N_{L_1}(x)|\ge d-1$.
			As $d_G(x)\le d$, $x$ has at most one neighbor in $L_3$. 
			Each vertex of $L_2\setminus B$ has at least one neighbor in $L_1$, so
			\(|L_2\setminus B|+(d-1)|B|\le e(L_1,L_2)\le d(d-1).
			\) 
			
			To bound the number of vertices beyond $L_2$, let $i\ge3$ and
			$x\in L_i$. Let $xpqr$ be the first four vertices of a shortest
			path from $x$ to $v$. Since $q\in L_{i-2}$ and $r\in L_{i-3}$,
			neither has a neighbor in $L_i\cup L_{i+1}$. By \Cref{lem:fork-path}, 
			$x$ has at most one neighbor in $L_i\cup L_{i+1}$ and hence at least 
			two neighbors in $L_{i-1}$ since $\delta(G)\ge3$.  %Counting the edges between consecutive layers, 
			We have
			$2|L_3|\le e(B,L_3)\le |B|$ and $ 2|L_{i+1}|\le e(L_i,L_{i+1})\le |L_i|$ for $i\ge3.
			\)
			Thus $\sum_{i\ge3}|L_i|\le 2|L_3|\le |B|$. Since $d\ge3$, we have
			\( |V(G)|\le 1+d+|L_2|+|B|
			\le 1+d+|L_2\setminus B|+(d-1)|B|\le 1+d^2.
			\)
			
			Hence in either case $343\le |V(G)|\le1+d^2$, and so $d\ge19$. \qed
			
			\vspace{3mm}
			\par \emph{Claim 2. $G$ contains a $K_{2,16}$ as a subgraph.}
			\par \emph{Proof of the Claim 2.} 
			%We now show that $G$ contains a $K_{2,16}$ as a subgraph.
			Suppose to the contrary that it does not. For every $x\in L_2$,
			$v$ and $x$ have at most $15$ common neighbors, so $|N_{L_1}(x)|\le15$. 
			If $L_3\ne\varnothing$, then $|N_{L_1}(x)|\ge d-1\ge \lceil\sqrt{342}\rceil-1= 18$ when $x\in B$ as shown above, a contradiction.  
			%$B\ne\varnothing$ and each vertex of $B$ has at least $d-1\ge18$ neighbors in $L_1$, a contradiction.
			Thus $B=\varnothing$ and $V(G)=\{v\}\cup L_1\cup L_2$. 
			
			We show that every vertex of $L_2$ has at least three neighbors
			in $L_1$. If $xy\in E(G[L_2])$, choose $w\in N_{L_1}(x)$.
			Since $G$ is $K_3$-free, $vwxy$ is an induced path. By \Cref{lem:fork-path},
			\(d-1\le |N_{L_1}(x)|+|N_{L_1}(y)|\le30.
			\) 
			In particular, $|N_{L_1}(x)|\ge d-1-15\ge3$. If $x\in L_2$ has no
			neighbor in $L_2$, then $|N_{L_1}(x)|=d_G(x)\ge3$ as well.
			Hence $3|L_2|\le e(L_1,L_2)\le d(d-1)$.
			If $d\le31$, then
			\(|V(G)|\le 1+d+\frac{d(d-1)}3\le342,
			\) 
			a contradiction. Thus $d\ge32$. Since an edge in $G[L_2]$ would
			give $d-1\le30$, $L_2$ is independent. 
			
			Choose $w\in L_1$ with $|N_{L_2}(w)|$ as small as possible. Since
			$L_1$ is independent and $\delta(G)\ge3$, $w$ has two distinct
			neighbors $x_1,x_2$ in $L_2$.
			As $d\ge32$ and each of $x_1,x_2$ has at most $15$ neighbors in
			$L_1$, there is a vertex $w'\in L_1$ adjacent to neither $x_1$ nor
			$x_2$. Since $|N_{L_2}(w')|\ge|N_{L_2}(w)|$ by the choice of $w$, 
			we may choose $x\in N_{L_2}(w')\setminus N_{L_2}(w)$.
			Then $wvw'x$ is an induced path.
			As $L_2$ is independent, neither $x_1$ nor $x_2$ is adjacent to
			$w'$ or $x$, contrary to \Cref{lem:fork-path}. This proves that 
			$G$ contains a $K_{2,16}$.\qed
			
			By Claim 2, we have shown that $G$ contains a $K_{2,16}$ but no $K_{4,4}$
			as a subgraph. We distinguish two cases according to whether
			$G$ contains a $K_{3,8}$ as a subgraph. 
			To treat these two cases
			together, put $m_2=16$, $m_3=8$ and $m_4=4$. 
			%Let $j=3$ if $G$ contains a $K_{3,8}$ as a subgraph, and let $j=2$ otherwise. Then $G$ contains a $K_{j,m_j}$ but no $K_{j+1,m_{j+1}}$ as a subgraph.
			Choose $j\in\{2,3,4\}$ as large as possible such that $G$
			contains a $K_{j,m_j}$ as a subgraph. Then $j=2$ or $3$. 
			%put $m_2=16$, $m_3=8$ and $m_4=4$. Choose $j\in\{2,3,4\}$ as large as possible such that $G$ contains a $K_{j,m_j}$ as a subgraph.  Since $G$ contains no $K_{4,4}$, we have $j=2$ or $3$. 
			Let $A$ be the part of size $j$ and let $W$ be the set of all common
			neighbors of the vertices of $A$. Then $|W|\ge m_j$, and both $A$
			and $W$ are independent since $G$ is $K_3$-free. By the choice of $j$,
			each $x$ outside $A\cup W$ has at most $m_{j+1}-1$ neighbors in $W$,
			since otherwise $A\cup\{x\}$ would have at least $m_{j+1}$ common
			neighbors. Let
			\(X=\{x\in V(G)\setminus(A\cup W):N_W(x)\ne\varnothing\},\ D=V(G)\setminus(A\cup W\cup X).
			\)
			
			We claim that $N(x)\subseteq W$ for each $x\in X$. 
			Otherwise, suppose that $y\in N_{V(G)\setminus W}(x)$. 
			Since $N_W(x)\ne\varnothing$ and $G$ is $K_3$-free, 
			$N_A(x)=\varnothing$. Then $y\in N_{V(G)\setminus (A\cup W)}(x)$. 
			%$x$ has no neighbor in $A$.
			%has a neighbor $y$ outside $A\cup W$.
			%Since $x$ has a neighbor in $W$ and $G$ is $K_3$-free, $x$ has no neighbor in $A$. Suppose that $x$ has a neighbor $y$ outside $A\cup W$. 
			Choose $w\in N_W(x)$. 
			Since $y\notin W$, 
			there is a vertex $a\in A$ such that $ay \notin E(G)$,
			%is not adjacent to $y$, 
			then $awxy$ is an induced path, whereas
			at least
			\(|W|-2(m_{j+1}-1)\ge m_j-2(m_{j+1}-1)=2
			\)
			vertices of $W$ are adjacent to neither $x$ nor $y$, contrary to
			\Cref{lem:fork-path}. This proves the claim.
			
			Since $N(x)\subseteq W$ and by the definition of $D$, $E(D,W\cup X)=\varnothing$. 
			%there are no edges between $D$ and $W\cup X$. 
			Since $G$ is connected, %$E(D,A)\ne\varnothing$.
			each component of $G[D]$ has a neighbor in $A$. 
			Each $u\in D$ has at most $j-1$ neighbors
			in $A$, since otherwise $u\in W$.
			
			\medskip\noindent\textit{Case 1. $j=2$.}
			
			Since $|A|=2$ and $\delta(G)\ge3$, each vertex of $W$ has a neighbor
			in $X$. Choose an edge $wx$ with $w\in W$ and $x\in X$.
			If $D\ne\varnothing$, choose $u\in D$ with $a\in N_A(u)$. 
			%a neighbor $a\in A$.
			As $a$ is the only neighbor of $u$ outside $D$, 
			%$u$ has at least two neighbors in $D$. Neither of them is adjacent to $w$ or $x$, 
			$u$ has at least two neighbors $u_1,u_2\in D$. Then %$wu_1,wu_2,xu_1,xu_2\notin E(G)$, it follows that 
			$G[\{u;u_1,u_2,a,w,x\}]\cong \fork$, a contradiction.  
			%and $uawx$ is an induced path, contrary to \Cref{lem:fork-path}.
			Thus $D=\varnothing$. Now $G$ is bipartite with parts $A\cup X$
			and $W$, and both vertices of $A$ are adjacent to every vertex of
			$W$.  $G$ admits a nowhere-zero $3$-flow by \Cref{lem:twouniversal}.
			
			\medskip\noindent\textit{Case 2. $j=3$.}
			
			Since $|W|\ge8$, to apply \Cref{lem:threeterminals} it remains to
			consider the components of $G-A$. Each component $C$ of $G[W\cup X]$
			is bipartite with parts $V(C)\cap W$ and $V(C)\cap X$, and
			$N_C(a)=V(C)\cap W$ for every $a\in A$. This includes a singleton
			component in $W$.
			
			Let $C$ be a component of $G[D]$. Since $\delta(G)\ge3$, 
			each vertex of $C$ has at least one neighbor in $C$ and  at most
			two neighbors  in $A$.  
			For every path
			$uvw$ in $C$, we have $N_A(u)=N_A(w)$. Otherwise, by symmetry, let
			$a\in N_A(u)\setminus N_A(w)$. Then $auvw$ is an induced path and
			no vertex of $W$ is adjacent to $v$ or $w$, contrary to
			\Cref{lem:fork-path}.
			
			Since $C$ has a neighbor in $A$, choose an edge $pq$ of $C$ with
			$N_A(p)\ne\varnothing$. Put $A_1=N_A(p)$ and $A_2=N_A(q)$.
			Since $G$ is $K_3$-free, $A_1\cap A_2=\varnothing$, so $A_1\ne A_2$.
			For any two adjacent edges $uv,vw$ of $C$, we have $N_A(u)=N_A(w)$,
			so $\{N_A(u),N_A(v)\}=\{N_A(v),N_A(w)\}$. Since $C$ is connected,
			$\{N_A(u),N_A(v)\}=\{A_1,A_2\}$ for every $uv\in E(C)$.
			Thus $C$ is bipartite with parts
			$P=\{u\in V(C):N_A(u)=A_1\}$ and $Q=\{u\in V(C):N_A(u)=A_2\}$.
			
			We claim that one of $A_1,A_2$ has size two. Otherwise both have
			size at most one. Since $A_1\ne\varnothing$, we may write $A_1=\{a\}$ and
			choose $b\in A\setminus(A_1\cup A_2)$. For $u\in P$ and $w\in W$,
			$uawb$ is an induced path. Since $d_G(u)\ge3$, $u$ has at least two
			neighbors in $Q$, neither of which is adjacent to $w$ or $b$,
			contrary to \Cref{lem:fork-path}. Hence, by symmetry, we may assume
			that $|A_1|=2$. Thus every component of $G-A$ satisfies the required
			conditions, and \Cref{lem:threeterminals} gives a nowhere-zero
			$3$-flow on $G$.
			
			Finally, suppose that $G$ is $\{Z_1,\fork\}$-free. If $G$ is
			$K_3$-free, the first assertion applies. Otherwise, by
			\Cref{thm:olariu-z1-free}, $G$ is complete multipartite.
			Since $G$ contains a triangle, it has at least three parts and is
			therefore $2$-connected. As $|V(G)|\ge343$, \Cref{fnd:multipartite}
			gives a nowhere-zero $3$-flow.
		\end{proof}

		For \Cref{case:twok}, we use a subgraph isomorphic to $K_5^-$ or two vertices of degree two with the same neighborhood. 
		%The following lemmas and the assertion of \Cref{two:positive} for minimum degree at least two are due to Li and Liao~\cite[Section~3]{LiLiao}. Their proof also gives $\Z$-connectivity when the minimum degree is at least three.
		
		\begin{lemma}
			\label{two:absorption}
			Let  $G$ be a $2K_2$-free graph of minimum degree at least two. % $\delta(G)\ge2$.
			If $G$ contains a subgraph $K_5^-$,
			then $G$ is $\Z$-connected.
		\end{lemma}
		
		\begin{proof}
			Let $Q$ be the vertex set of  $K_5^-$. By \Cref{fnd:special graphs}, $G[Q]$ is $\Z$-connected. Choose a vertex set $U$ which contains $Q$, maximal under inclusion, such that $G[U]$ is $\Z$-connected.
			Now it suffices to prove $U=V(G)$.
			
			If there exists a vertex $x\notin U$ such that $|N_U(x)|\ge 2$,
			then
			\Cref{fnd:operations} would imply that $G[U\cup\{x\}]$ is
			$\mathbb Z_3$-connected. This contradicts the choice of $U$.
			Thus every vertex outside $U$ has at most one neighbor in $U$.
			
			Suppose that there exist vertices $u,v\notin U$ with $uv\in E(G)$, and let
			\(
			R=(N_G(u)\cup N_G(v))\cap Q.
			\)
			Since $Q\subseteq U$ and each of $u,v$ has at most one neighbor in $U$,
			we have that $|R|\le2$. Hence $|Q\setminus R|\ge3$.
			Since $G[Q]$ contains $K_5^-$, the graph induced by any three vertices of $Q$ has at least
			two edges. We can therefore choose an edge $ab$ with $a,b\in Q\setminus R$.
			By the definition of $R$, neither $u$ nor $v$ is adjacent to $a$ or $b$.
			Since $u,v\notin U$ and $a,b\in Q\subseteq U$, $G[\{a,b,u,v\}]\cong 2K_2$, which contradicts the assumption that $G$ is $2K_2$-free.
			It follows that $V(G)\setminus U$ is independent, and $N_G(x)\subseteq U$ for any $x\notin U$.
			Now $d_{U}(x)=d_G(x)\ge\delta(G)\geq2$ contradicts the fact that $x$ has at most one neighbor in $U$. Hence $U=V(G)$, and $G$ is $\mathbb Z_3$-connected.
		\end{proof}
		
		\begin{lemma}
			\label{two:twins}
			Let  $G$ be a $2K_2$-free graph of minimum degree at least two.  If there exist distinct vertices $x,y$ satisfying
			\(
			N_G(x)=N_G(y)=\{a,b\},
			\)
			then $G$ admits a nowhere-zero $3$-flow.
		\end{lemma}
		
		\begin{proof}
			Let  $G$ be a  $2K_2$-free graph with $\delta(G)\ge2$.  Suppose that  there are distinct vertices $x,y$ such that
			\(
			N_G(x)=N_G(y)=\{a,b\}. 
			\) 
			Then we get two internally vertex-disjoint $a-b$ paths $axb$ and $ayb$.
			Replace the paths $axb$ and $ayb$ by two parallel edges $e$ and $e'$
			joining $a$ and $b$, respectively.
			By \Cref{fnd:operations}, this preserves the existence of a nowhere-zero
			$3$-flow. The two parallel edges $e,e'$ form a $\mathbb Z_3$-connected subgraph $P$.
			Contract this subgraph $P$ to a vertex $z$. We continue to use $z$ for the
			vertex containing $a,b$ after any further contractions.
			If $ab\in E(G)$, this edge becomes a loop and is deleted.
			
			Let $S=V(G)\setminus\{a,b,x,y\}$. For each edge $uv\in E(G[S])$,
			at least one of $u,v$ is adjacent to $a$ in $G$.
			Otherwise, since $N_G(x)=\{a,b\}$, the vertices $a,x,u,v$ would
			induce exactly the two edges $ax$ and $uv$, which is isomorphic to $2K_2$, a contradiction.
			The same argument with $bx$ shows that at least one of $u,v$ is
			adjacent to $b$ in $G$.
			
			We partition $S$ into four sets according to adjacency in the original graph:
			let $C$ consist of the common neighbors of $a,b$, let $A$ consist of the
			vertices adjacent to $a$ but not $b$, let $B$ consist of the vertices
			adjacent to $b$ but not $a$, and let $D$ consist of the vertices adjacent
			to neither $a$ nor $b$.
			The preceding paragraph shows that every edge of $G[S\setminus C]$
			joins $A$ to $B$. In particular, $G[A\cup B]$ is bipartite,
			and every neighbor in $G$ of a vertex in $D$ belongs to $C$.
			
			Each vertex $c\in C$ has two edges incident with $z$, coming from $ca$ and $cb$.
			Contract a pair of these edges to identify $c$ with $z$, and repeat this process for every vertex of $C$. After these contractions, every edge incident
			with a vertex of $D$ joins it to $z$.
			
			These contractions do not change the degree of any vertex not yet
			identified with $z$, with parallel edges counted separately. 
           Indeed,  each edge with exactly one endvertex in the contracted set is retained, with that endvertex replaced by $z$. Parallel edges are counted separately.  
			%Indeed, an edge incident to a vertex being contracted becomes an edge to $z$ and is not deleted. 
            Every loop created by a contraction is at $z$.
			Also, suppressing $x,y$ did not change the degree of any vertex of $S$.
			Thus every remaining vertex other than $z$ has degree at least two.
			In particular, each vertex of $D$ has at least two edges incident to $z$.
			Contract a pair of these edges to identify it with $z$.
			
			Continue to identify a vertex with $z$ whenever it has at least two
			edges incident to $z$, by contracting a pair of those edges.
			Each pair is $\mathbb Z_3$-connected by \Cref{fnd:operations},
			and each contraction reduces the number of vertices.
			Let $H$ be the graph when no such vertex remains.
			
			If $H$ has a vertex other than $z$, let $F=H-z$.
			Every vertex of $F$ comes from $A\cup B$, and the edges between these
			vertices are unchanged from $G$. Hence $F$ is bipartite.
			Each vertex of $F$ has at least one edge incident to $z$, coming from its
			original edge incident to $a$ or $b$. Since no further contraction is possible,
			it has exactly one edge to $z$. Its degree in $H$ is at least two,
			so it has a neighbor in $F$. Thus $F$ has no isolated vertices and
			$H=K_1\vee F$. By \Cref{fnd:bipartite-cone}, $H$ has a nowhere-zero
			$3$-flow. If only $z$ remains, then $H$ has no edges, and the empty
			assignment is a nowhere-zero $3$-flow.
			
			Since subdivision and contracting a $\mathbb{Z}_3$-connected subgraph preserve a nowhere-zero $3$-flow of $G$, we can recover a nowhere-zero $3$-flow of $G$ from the nowhere-zero $3$-flow of $H$.  
		\end{proof}
		
		%Reverse these contractions. Each contracted pair of edges is $\mathbb Z_3$-connected, so at each step \Cref{fnd:operations}(3) extends the flow. Finally replace $e$ and $e'$ by $axb$ and $ayb$, copying the direction and value of each edge along its path. This gives a nowhere-zero $3$-flow on $G$.
		%\end{proof}
		
		The next lemma gives a bound on the chromatic number. We use it to find a large independent set in the proof of \Cref{two:positive}.
		
		\begin{lemma}\label{two:coloring}
			Let $k\ge1$ be an integer. If $G$ is a $2K_2$-free graph with clique number at most $k$,
			then $\chi(G)\le2^k-1$.
		\end{lemma}
		
		\begin{proof}
			Let $G$ be a $2K_2$-free graph with clique number at most $k$.
			We use induction on $k$. For $k=1$, the graph is edgeless and one color suffices.
			Let $k\ge 2$, and assume that the result holds
			for every $2K_2$-free graph $H$ with clique number at most $k-1$.
			If $G$ has no edges, the result again holds. Otherwise, choose an
			edge $ab$ and let
			\(
			X=N_G(a), Y=N_G(b)\setminus X,
			Z=V(G)\setminus(X\cup Y).
			\)
			We find that  $V(G)$ is partitioned into $X,Y,Z$. Since $ab\in E(G)$, we have
			$b\in X$ and $a\in Y$, therefore every vertex of $Z$ is different from
			$a,b$ and is adjacent to neither of them.
			
			Every clique in $G[X]$, together with $a$, induces a clique in $G$.
			Hence every clique of $G[X]$ has at most $k-1$ vertices.
			Similarly,
			we have that every clique of $G[Y]$ has at most $k-1$ vertices.
			We claim that $Z$ is independent. Otherwise,
			suppose that  $uv\in E(G[Z])$. Then the four vertices $a,b,u,v$ induce exactly
			the two edges $ab$ and $uv$. This contradicts the assumption that
			$G$ is $2K_2$-free.
			
			Since  $G$ is $2K_2$-free, both $G[X]$ and $G[Y]$ are 
			$2K_2$-free.
			By the induction hypothesis, each has a proper coloring
			with at most $2^{k-1}-1$ colors. Use disjoint sets of colors for
			$G[X]$ and $G[Y]$, and give every vertex of $Z$ one new color.
			Vertices in different sets receive different colors, so this gives
			a proper coloring of $G$ with at most
			\(
			2(2^{k-1}-1)+1=2^k-1
			\)
			colors. This completes the induction.
		\end{proof}
		
		For a $\{K_5,2K_2\}$-free graph, \Cref{two:coloring} with $k=4$ gives the following corollary.
		
		\begin{corollary}\label{two:coloring_coro}
			Every $\{K_5, 2K_2\}$-free graph has a proper coloring with at most $15$ colors.
		\end{corollary}
		
		\begin{theorem}\label{two:positive}
			For each integer $t\ge2$, let
			$
			N(t)=15\bigl(15(t-1)+12\bigr).
			$
			Every $\{2K_2,K_{2,t}\}$-free graph $G$ with $\delta(G)\ge2$
			and $|V(G)|\ge N(t)$ admits a nowhere-zero $3$-flow. If $\delta(G)\ge3$, then $G$ is $\Z$-connected.
		\end{theorem}
		
		\begin{proof}
			If $G$ contains $K_5$, then it contains $K_5^-$ as a subgraph,
			so \Cref{two:absorption} gives $\Z$-connectivity.
			We may therefore assume that every clique of $G$ has at most four vertices.
			By \Cref{two:coloring_coro}, choose a proper coloring of $G$
			with at most $15$ colors. By averaging, there exists a  color class $I$ such that
			\(
			|I|\ge\frac{|V(G)|}{15}\ge15(t-1)+12.
			\)
			For each $v\notin I$, write $N_I(v)=N_G(v)\cap I$.
			
			Let $u,v\notin I$ be distinct nonadjacent vertices.
			We claim that $N_I(u)\subseteq N_I(v)$ or $N_I(v)\subseteq N_I(u)$ when $uv\notin E(G)$. Otherwise, there exist vertices $i,j$ satisfying
			\(
			i\in N_I(u)\setminus N_I(v), j\in N_I(v)\setminus N_I(u).
			\)
			Since $uv\notin E(G)$ and $I$
			is independent, the only edges among them are $ui$ and $vj$, which  induce a $2K_2$, a contradiction.
			
			Let
			\(
			C=\{v\in V(G)\setminus I:|N_I(v)|\ge t\}.
			\)
			We show that $C$ is a clique. Suppose that $u,v\in C$ are distinct
			and nonadjacent. By the preceding paragraph, we may assume that
			$N_I(u)\subseteq N_I(v)$ symmetrically. Choose $t$ vertices $\{x_1,x_2,\cdots,x_t\}$  in $N_I(u)$,
			then we have that $x_ix_j\notin E(G), ux_i\in E(G),vx_i\in E(G)$ for any $\{i,j\}\subseteq \{1,2,\cdots, t\}$.
			Since $uv \notin E(G)$, $G[\{u,v;x_1,x_2,\cdots, x_t\}]\cong K_{2,t}$,
			a contradiction. Hence $C$ is a clique, and $|C|\le4$.
			
			Let $L=V(G)\setminus(I\cup C)$. Each vertex of $L$ has at most
			$t-1$ neighbors in $I$.
			Intersect $L$ with the color classes of the
			chosen coloring, and denote the nonempty intersections by
			$L_1,\ldots,L_r$, where $r\le15$.
			For each $s$, choose $w_s\in L_s$
			with $|N_I(w_s)|$ as large as possible.
			Since $L_s$ is independent,
			the neighborhoods in $I$ of any two of its vertices are comparable
			by inclusion.
			The choice of $w_s$ therefore gives
			$N_I(v)\subseteq N_I(w_s)$ for every $v\in L_s$. Thus
			\(
			\left|\bigcup_{v\in L_s}N_I(v)\right|
			=|N_I(w_s)|\le t-1.
			\)
			It follows that
			\(
			\left|\bigcup_{v\in L}N_I(v)\right|\le r(t-1)\le15(t-1).
			\)
			This inequality also holds when $L$ is empty.
			
			Set
			\(
			J=I\setminus\bigcup_{v\in L}N_I(v).
			\)
			Then $|J|\ge12$.
			For any $j\in J$,
			$N_I(j)=\varnothing$
			since
			$I$ is independent and $N_L(j)=\varnothing$ by the definition of $J$,
			then $N_G(j)\subseteq C$.
			Since $\delta(G)\geq 2$, $|N_G(j)|\ge 2$.
			Therefore, a set of size at most four has at most 
			\(
\binom42+\binom43+\binom44=11 \)  
			subsets of size at least two. Since $|J|\ge12$, there are distinct
			vertices $x,y\in J$ such that
			\(
			N_G(x)=N_G(y)=U\subseteq C
			\) for $|U|\ge2$.
			
			If $|U|=2$, then $d_G(x)=2$ and \Cref{two:twins} gives a nowhere-zero $3$-flow on $G$.
			If $|U|\ge3$, choose three vertices of $U$. They form a triangle,
			since $C$ is a clique. Both $x$ and $y$ are adjacent to all three,
			whereas $x$ and $y$ are nonadjacent, since they belong to $I$.
			These five vertices therefore induce a $K_5-e$.
			\Cref{two:absorption} again gives $\Z$-connectivity.
			This completes the proof.
		\end{proof}
		
		The minimum degree assumption for $\Z$-connectivity in \Cref{two:positive} cannot be lowered to two. Let $G=K_2\vee nK_1$, where $n\ge2$.  Thus $G$ is $\{2K_2,K_{2,t}\}$-free for every $t\ge2$ but is not $\Z$-connected. 
		If $G$ were $\Z$-connected, then adding a vertex whose neighborhood
		is the independent set would preserve $\Z$-connectivity by
		\Cref{fnd:operations}(2), since $n\ge2$. The resulting graph is 
		$(K_2\cup K_1)\vee nK_1$, which has no nowhere-zero $3$-flow by graph $G_1$ in 
		\Cref{lem:counterexamples}, a contradiction.
		
		Since a $3$-edge-connected graph has minimum degree at least three, \Cref{two:positive} proves \Cref{case:twok}. 
		It remains to prove \Cref{thm:case4,thm:case5,thm:case6}. In each case one of the forbidden graphs is an independent set. The other is the disjoint union of two complete graphs in \Cref{thm:case4,thm:case5}, and is $L_b$ in \Cref{thm:case6}.
		
		\begin{theorem}\label{thm:independent}
			Let $r\ge3$ and let $G$ be a $\{rK_1,H\}$-free graph.
			If there is an integer $q$ such that $|V(G)|\ge R(r,q)$ and one
			of the following holds, then $G$ is $\mathbb Z_3$-connected and
			hence admits a nowhere-zero $3$-flow.
			\begin{enumerate}[label=\textup{(\roman*)}]
				\item $r=3$, $H=K_3\cup K_a$ with $a\ge3$, $\delta(G)\ge3$,
				and $q=\max\{5,a+3\}$.
				\item $r\ge4$, $H=K_2\cup K_a$ with $a\ge2$, $\delta(G)\ge2$,
				and $q=\max\{5,a+2\}$.
				\item $H=L_b$ with $b\ge3$, $G$ is connected,
				and $q=\max\{5,2b-3\}$.
			\end{enumerate}
		\end{theorem}
		
		\begin{proof}
			Since $G$ is $rK_1$-free and $|V(G)|\ge R(r,q)$, $G$ contains a clique of order $q$ with vertex set $Q$.  As $q\ge5$,
			$G[Q]$ is $\Z$-connected by \Cref{fnd:special graphs}(2).
			
			In (i) and (ii), take a maximal $\F$-connected induced subgraph $G[U]$
			containing $Q$. By \Cref{fnd:operations}(2), each vertex outside $U$ has at most one neighbor in $U$. 
			
			In (i), if two vertices $q_1,q_2$ outside $U$ are nonadjacent, then there is a $q_3\in Q$ such that $q_1q_3,q_2q_3\notin E(G)$,  
			%at least $q-2>0$ vertices of $Q$ would be adjacent to neither of them, 
			we have that $G[\{q_1,q_2,q_3\}]\cong 3K_1$, a contradiction. 
			%The two outside vertices and one such vertex of $Q$ would induce $3K_1$. 
			Hence the vertices outside $U$ induce a clique. 
			Then we prove that $U=V(G)$. Otherwise, suppose that $x\notin U$. Then $\delta(G)\ge3$ gives two distinct neighbors $y,z\in N(x)\setminus U$, and then $G[\{x,y,z\}]\cong K_3$.  
			%of $x$ outside $U$. Thus $x,y,z$ form a triangle. 
			At least $q-3\ge a$ vertices of $Q$ have no neighbor in $xyz$.
            Any $a$ of these vertices together with $x, y, z$ induce $K_3\cup K_a$, 
			a contradiction.
			%Any $a$ of them together with the triangle induce $K_3\cup K_a$, a contradiction. 
			Hence $U=V(G)$.
			
			In (ii), if $x\notin U$, then $\delta(G)\ge2$ gives a neighbor $y\in N(x)\setminus U$. 
			%of $x$ outside $U$. 
			At least $q-2\ge a$ vertices of $Q$ are adjacent
			to neither $x$ nor $y$.  %then we get an induced 
			Any $a$ of them together with $x,y$ induce
			$K_2\cup K_a$, a contradiction. Again $U=V(G)$.
			
			In (iii), let $h\notin Q$ have a neighbor in $Q$. 
			If $h$ has
			$b-1$ nonneighbors in $Q$, they would induce $L_b$ together with $h$ 
			and one of its neighbors in $Q$, a contradiction. Thus $h$ has at least $q-b+2\ge b-1$
			neighbors in $Q$. 
			If a neighbor $z$ of $h$ were at distance two from
			$Q$, then $z$, $h$, and $b-1$ of these neighbors in $Q$ would induce
			$L_b$, a contradiction. Since $G$ is connected, every vertex outside $Q$ is at
			distance one from $Q$ and hence has at least $b-1\ge2$ neighbors there.  We may add these vertices to $Q$  by
			\Cref{fnd:operations}(2). 
			
			Thus $G$ is $\Z$-connected in all three cases. 
		\end{proof}

		%\section{\texorpdfstring{Proofs of sufficiency in \Cref{thm:single,thm:main}}{}}\label{sec:obstructions_2}
		
		Up to now, we have proved the sufficient part of all pairs in  \Cref{thm:main}.  
		The necessity has been proved in \Cref{sec:obstructions} and we complete the proof of  \Cref{thm:main}. 
		%\medskip\noindent\textbf{The sufficiency part.}
		%	For \Cref{case:claw}, apply \Cref{thm:claw-triangles}, since every 	$3$-edge-connected graph is connected and has minimum degree at least three.	For \Cref{case:$Z_1$}, the forest $S_{1,1,3}$ is covered by \Cref{thm:fork}.
		%	The graphs $K_{1,3}\cup 2K_1$ and $P_3\cup sK_1$ are covered by \Cref{thm:path-isolates}.
		%	In each case \Cref{cor:basic_2} allows us to pass from $K_3$ to $Z_1$.
		%	\Cref{two:positive} gives \Cref{case:twok}. Finally, parts (i), (ii), and (iii) of \Cref{thm:independent} give
		%	\Cref{thm:case4}, \Cref{thm:case5}, and \Cref{thm:case6}, respectively.
		%	\qed
		%	
		
		\section{Concluding remarks}
		The characterizations in \Cref{thm:single,thm:main} also hold for the class of connected graphs of minimum degree at least three.
		%\Needspace{13\baselineskip}
		
		\begin{corollary}\label{cor:minimum-degree_1}
			Let $H$ be a  graph of order at least three.
			There exists an integer $n_0$ such that every connected 
			$H$-free graph of  minimum degree at least three and order at least $n_0$ has a nowhere-zero $3$-flow if
			and only if $H$ is an induced subgraph of $P_3$ or $K_1\cup K_2$.
		\end{corollary}
		
		\begin{corollary}\label{cor:minimum-degree_2}
			Let $S,\ T$ be a pair of graphs such that neither \( S \) nor \( T \)  is an induced subgraph of \( P_3 \) or  $K_1\cup K_2$. 
			Then there exists an integer $n_0$ such that every connceted 
			$\{S,T\}$-free  graph of minimum degree at least three and order at least $n_0$ admits a
			nowhere-zero $3$-flow if and only if one of the following holds (up to symmetry): 
			\begin{enumerate}[label=\textup{(\arabic*)},ref=\thetheorem\textup{(\arabic*)}]
				\item%\label[theorem]{case:claw} 
				$\{S,T\}\preceq\{K_{1,3},2K_3\}$; 
				\item%\label[theorem]{case:$Z_1$} 
				$\{S,T\}\preceq\{Z_1,S_{1,1,3}\}$, $\{Z_1,K_{1,3}\cup 2K_1\}$, or $\{Z_1,P_3\cup sK_1\}$ for some integer $s\ge1$;   
				\item%\label[theorem]{case:twok} 
				$\{S,T\}\preceq\{K_{2,t},2K_2\}$ for some integer $t\ge2$;
				\item%\label[theorem]{thm:case4} 
				$\{S,T\}\preceq\{3K_1,K_3\cup K_a\}$ for some integer $a\ge3$;
				\item%\label[theorem]{thm:case5} 
				$\{S,T\}\preceq\{rK_1,K_2\cup K_a\}$ for some integers $r\ge4$ and $a\ge2$;
				\item $\{S,T\}\preceq\{rK_1,L_b\}$ for some integers $r\ge3$ and $b\ge3$.
			\end{enumerate}
		\end{corollary}
		\begin{proof}[Proof of \Cref{cor:minimum-degree_1,cor:minimum-degree_2}]
			Since every $3$-edge-connected graph is connected and has minimum
			degree at least three, necessity follows from \Cref{thm:single,thm:main}.
			For sufficiency, observe that the proofs of sufficiency in
			\Cref{thm:single,thm:main}, including the reduction in the proof
			of \Cref{cor:basic_2}, use $3$-edge-connectivity only to ensure
			connectedness and minimum degree at least three.
		\end{proof}

		By \Cref{cor:basic_1}, the minimum degree bound in \Cref{cor:minimum-degree_1} can be lowered to two. The bound in Corollary
		\Cref{cor:minimum-degree_2} is sharp in general.
		%The minimum degree in \Cref{cor:minimum-degree_1,cor:minimum-degree_2} cannot be lowered to two. 
		Subdivide one edge of $K_4$ arbitrarily many times. The resulting graph is connected and claw-free. Indeed, every vertex of degree three has two adjacent neighbors. All triangles contain the two vertices of $K_4$ off the subdivided edge, so the graph is also $2K_3$-free. By \Cref{fnd:operations}(4) it has no nowhere-zero $3$-flow, since $K_4$ has none. Connectedness is also necessary in general. For $n\ge4$, the disjoint union $K_4\cup K_n$ is $P_3$-free and has minimum degree three, but its $K_4$ component has no nowhere-zero $3$-flow.
		
		We next consider $\F$-connectivity. As in
		\Cref{cor:minimum-degree_1,cor:minimum-degree_2}, the following
		characterizations also hold for connected graphs of minimum
		degree at least three.

		\begin{corollary}\label{cor:z3-single}
			Let $H$ be a graph of order at least three. There exists an integer
			$n_0$ such that every $3$-edge-connected $H$-free graph of order at
			least $n_0$ is $\F$-connected if and only if $H=P_3$.
		\end{corollary}
		
		\begin{corollary}\label{cor:z3-pair}
			Let $S,\ T$ be a pair of graphs such that neither $S$ nor $T$ is an
			induced subgraph of $P_3$.
			Then there exists an integer $n_0$ such that every $3$-edge-connected
			$\{S,T\}$-free graph of order at least $n_0$ is $\F$-connected if and
			only if one of the following holds (up to symmetry).
			\begin{enumerate}[label=\textup{(\arabic*)},ref=\thetheorem\textup{(\arabic*)}]
				\item $\{S,T\}\preceq\{K_{1,3},2K_3\}$.
				\item $\{S,T\}\preceq\{Z_1,K_{1,3}\}$.
				\item $\{S,T\}\preceq\{K_{2,t},2K_2\}$ for some integer $t\ge2$.
				\item $\{S,T\}\preceq\{3K_1,K_3\cup K_a\}$ for some integer $a\ge3$.
				\item $\{S,T\}\preceq\{rK_1,K_2\cup K_a\}$ for some integers $r\ge4$ and $a\ge2$.
				\item $\{S,T\}\preceq\{rK_1,L_b\}$ for some integers $r\ge3$ and $b\ge3$.
				\item $\{S,T\}\preceq\{K_1\cup K_2,K_{3,t}\}$ for some integer
				$t\ge3$.
			\end{enumerate}
		\end{corollary}
		
		\begin{proof}[Proof of \Cref{cor:z3-single,cor:z3-pair}]
			%Every $3$-edge-connected graph is connected and has minimum degree  at least three. We prove sufficiency for connected graphs of minimum degree at least three and necessity for $3$-edge-connected graphs.
			
			Let $G$ be connected with $\delta(G)\ge3$. If $G$ is $P_3$-free,
			then $G$ is complete and hence $\F$-connected for $|V(G)|\ge5$
			by \Cref{fnd:special graphs}(2).
			
			For the forbidden pairs, 
			the sufficiency of (1), (3)--(6) follows from
			\Cref{thm:claw-triangles}, \Cref{two:positive} and
			\Cref{thm:independent}, respectively.
			
			For (7), suppose that $G$ is $\{K_1\cup K_2,K_{3,t}\}$-free
			with $|V(G)|\ge t+3$. Since $G$ is $(K_1\cup K_2)$-free,
			$G$ is complete multipartite. 
			If $G$ is complete, then $G$ is $\F$-connected by
			\Cref{fnd:special graphs}(2). 
			If $G$ is complete bipartite, let $G=K_{p,q}$ with $3\le p\le q$.
			If $p=3$, then $q=|V(G)|-3\ge t$, contrary to the fact that
			$G$ is $K_{3,t}$-free. Thus $p,q\ge4$ and hence $G$ contains
			an induced $K_{4,4}$. Each vertex outside this $K_{4,4}$ has
			four neighbors in it. It follows from \Cref{fnd:special graphs}(3)
			and \Cref{fnd:operations}(2) that $G$ is $\F$-connected.  
			Otherwise, $G$ has at least three parts and some part $A$ has
			at least two vertices. Since $\delta(G)\ge3$, we have
			$|V(G)\setminus A|\ge3$. Choose two vertices from $A$ and three
			vertices from at least two distinct parts other than $A$.
			These five vertices induce either $K_{1,2,2}=W_4$ or $K_5^-$,
			both of which are $\F$-connected by \Cref{fnd:special graphs}(2)
			and (4). Since no three of the five vertices belong to the same
			part, every other vertex has at least three neighbors among them.
			Thus $G$ is $\F$-connected by \Cref{fnd:operations}(2).
			
			For (2), suppose that $G$ is $\{Z_1,\claw\}$-free with
			$|V(G)|\ge6$. Since $\delta(G)\ge3$ and $G$ is claw-free,
			$G$ contains a triangle. By \Cref{thm:olariu-z1-free}, $G$ is
			complete multipartite and hence $(K_1\cup K_2)$-free.
			Since $\claw$ is an induced subgraph of $K_{3,3}$, $G$ is also
			$K_{3,3}$-free. Thus (2) follows from (7) with $t=3$.
			
			Conversely, every $\F$-connected graph admits a nowhere-zero
			$3$-flow. By \Cref{thm:single}, we have $H=P_3$ or
			$H=K_1\cup K_2$. For every $n\ge3$, $K_{3,n}$ is
			$3$-edge-connected but is not $\F$-connected by
			\Cref{fnd:bipartite}(3). Since $K_{3,n}$ is $(K_1\cup K_2)$-free,
			we have $H=P_3$.
			
			For a forbidden pair, suppose first that one of $S$ and $T$ is
			$K_1\cup K_2$. By symmetry, we may assume that $S=K_1\cup K_2$.
			Since $K_{3,n}$ is $S$-free, $T$ must be an induced subgraph of
			$K_{3,n}$ for all sufficiently large $n$, giving (7). 
			We may therefore assume that neither $S$ nor $T$ is an induced
			subgraph of $P_3$ or $K_1\cup K_2$. Since every $\F$-connected
			graph admits a nowhere-zero $3$-flow, one of the six conditions
			in \Cref{thm:main} holds. It remains to consider
			\Cref{case:$Z_1$}. 
			By symmetry, we may assume that $T$ is an induced subgraph of $Z_1$.
			By the hypotheses on $S,T$, we have $T=K_3$ or $T=Z_1$. Thus $S$
			is an induced subgraph of $\fork$, $\claw\cup 2K_1$ or
			$P_3\cup sK_1$ for some $s\ge1$. In particular, $S$ is a forest
			of maximum degree at most three. Since $K_{3,n}$ is $T$-free,
			it must contain $S$ as an induced subgraph for all sufficiently
			large $n$. Every induced forest on at least three vertices in a complete bipartite graph
			is independent or a star. If $S$ is independent, then $S=rK_1$
			for some $r\ge3$, giving (6) since $Z_1=L_3$. Otherwise,
			$S=\claw$, giving (2).
		\end{proof}

%		\XY{??We now return to \Cref{thm:main} and show how to determine the
%			exceptions for nowhere-zero $3$-flows. 
%			%\begin{remark}
%			For a fixed pair $\{S,T\}$, we may take $n_0=5$ if either graph
%			is an induced subgraph of $P_3$ or $K_1\cup K_2$. Otherwise, put
%			$m=\max\{|V(S)|,|V(T)|\}$. To check the six conditions in
%			\Cref{thm:main}, it suffices to set all variable parameters equal
%			to $m+3$. Indeed, increasing a parameter preserves induced
%			subgraphs, and any embedding of $S$ or $T$ uses at most $m$
%			vertices. In $L_b$ we may also retain both ends of the pendant edge.
%			
%			If one of the six conditions holds, the proof of \Cref{thm:main}
%			gives a bound $n_0$. By \Cref{fnd:lift-integer}, all exceptions
%			can then be enumerated up to isomorphism by testing the
%			$3$-edge-connected $\{S,T\}$-free graphs of order less than $n_0$
%			for a modulo $3$-orientation.}
%		%\end{remark}
\section*{Data availability} 
No data was used for the research described in the article. 

\section*{Declaration of AI usage}
%The main body of this paper, excluding the Appendix, is entirely the authors' own work--all mathematical ideas, problem formulations, proof strategies, and arguments were conceived and developed solely by  the authors without AI-assistance. For the main text, ChatGPT was used exclusively as a proofreading aid to identify and correct typographical and linguistic errors and to improve the language of the manuscript. The Appendix, in contrast, involved AI‑assisted arguments; nevertheless, all AI‑generated content in the Appendix was carefully checked, revised, and independently verified by the authors. 
During the development and preparation of this manuscript, the author used ChatGPT on a limited basis to explore possible approaches to selected parts of the mathematical arguments (namely, 
searching for 3-edge-connected graphs admitting no nowhere-zero 3-flow and then characterizing and selecting these ten types  of graphs, 
generalizing the subsequent result on \(\mathbb{Z}_3\)-connectivity to obtain \Cref{cor:z3-pair}), 
%exploring some  3-edge-connected counterexample graphs that admit no nowhere-zero 3-flow and then identifying and characterizing then ten classes of graphs.
%locating the  \Cref{Seinsche}), 
and to improve the language and presentation of the paper. All AI-assisted arguments were carefully checked, revised, and independently verified by the author. Except for these limited uses, all ideas and proofs in the paper and their presentation were carried out by the author, who take full responsibility for the correctness and final content of the manuscript.		
		
		\section*{Acknowledgement}
		The author expresses her sincere gratitude to her advisor, Professor Jiaao Li, for the immensely 
		valuable suggestions and comments offered throughout this research. 
		Hongli Liao is partially supported by National Key Research and Development Program of China (No. 2022YFA1006400), National Natural Science Foundation of China (No. 12571371), Natural Science Foundation of Tianjin (No. 24JCJQJC00130), and the Fundamental Research Funds for the Central Universities, Nankai University (No. 63263076).
		
		%\Needspace{20\baselineskip}

	\end{document}